\documentclass[11pt]{article}
\usepackage[margin=1in]{geometry}
\usepackage{amsmath}
\usepackage{amsthm}            %
\usepackage{newtxtext}
\usepackage{newtxmath}
\usepackage{bm}
\usepackage{xcolor}

\usepackage[sort&compress]{natbib}
\bibpunct[, ]{[}{]}{,}{n}{}{,}%
\usepackage[colorlinks=true,linkcolor=blue!50!black,citecolor=blue!50!black,
  urlcolor=blue!50!black]{hyperref}
\hypersetup{pdftitle={Polyhedral Structures for Parametric Linear Programs}}

\theoremstyle{plain}
\newtheorem{theorem}{Theorem}
\newtheorem{proposition}{Proposition}
\newtheorem{lemma}{Lemma}
\newtheorem{corollary}{Corollary}
\newtheorem{claim}{Claim}
\theoremstyle{definition}
\newtheorem{definition}{Definition}

\newcommand{\BFa}{\bm{a}}
\newcommand{\BFb}{\bm{b}}
\newcommand{\BFc}{\bm{c}}
\newcommand{\BFd}{\bm{d}}
\newcommand{\BFe}{\bm{e}}
\newcommand{\BFg}{\bm{g}}
\newcommand{\BFm}{\bm{m}}

\newcommand{\BFu}{\bm{u}}
\newcommand{\BFv}{\bm{v}}
\newcommand{\BFw}{\bm{w}}
\newcommand{\BFx}{\bm{x}}
\newcommand{\BFy}{\bm{y}}
\newcommand{\BFz}{\bm{z}}
\newcommand{\BFA}{\bm{A}}

\newcommand{\BFC}{\bm{C}}

\newcommand{\BFF}{\bm{F}}
\newcommand{\BFG}{\bm{G}}

\newcommand{\BFU}{\bm{U}}
\newcommand{\BFV}{\bm{V}}
\newcommand{\BFzero}{\bm{0}}

\newcommand{\BFgamma}{\bm{\gamma}}
\newcommand{\BFlambda}{\bm{\lambda}}
\newcommand{\BFmu}{\bm{\mu}}
\newcommand{\BFsigma}{\bm{\sigma}}
\newcommand{\BFLambda}{\bm{\Lambda}}
\providecommand{\argmax}{\operatorname*{arg\,max}}

\usepackage[normalem]{ulem}

\begin{document}

\title{Polyhedral Structures for Parametric Linear Programs}

\author{%
  Carla Michini\thanks{Department of Industrial and Systems Engineering, University of Wisconsin--Madison, \texttt{michini@wisc.edu}}
  \and
  Yongjia Wang\thanks{Department of Industrial and Systems Engineering, University of Wisconsin--Madison, \texttt{ywang3296@wisc.edu}}
}

\date{\today}

\maketitle

\begin{abstract}
We derive upper bounds on the number of critical regions of multiparametric linear optimization problems
over two classes of polytopes: polytopes with few edge directions and
lattice polytopes. The first bound follows from the refinement of the normal fan
of the polytope by the normal fan of its edge-direction zonotope, whereas the
second is derived from a lattice structure in the objective-function space.
Although parametric linear optimization is intractable in general, we identify
classes of structured problems that remain tractable with several
parameters. By grounding our analysis in the polyhedral and
geometric properties of the feasible region, rather than in problem-specific
arguments, our framework yields bounds for structured classes such as
matroids, polymatroids and hypercubes, and it recovers known
single-parameter bounds based on edge directions. Moreover, the structures
underlying our bounds yield offline--online query algorithms that return an
optimal solution for any parameter value.

\end{abstract}

\section{Introduction}

In many engineering and data-driven applications, one must repeatedly solve linear programs that share the same feasible region but differ in their objective coefficients. \emph{Parametric optimization} provides a principled way to model and analyze this setting: rather than resolving each instance from scratch, one seeks a description of how optimal solutions and optimal values evolve as the objective changes. Such parametric descriptions are routinely used for sensitivity and scenario analysis, for deriving explicit feedback laws in systems and control, and for supporting long-horizon planning in process systems engineering.

In this work, we study multiparametric linear optimization problems, i.e., linear
optimization problems in which the objective coefficients are not fixed but vary as
parameters within a prescribed set. Formally, we are given vectors
$\BFc_0,\BFc_1,\ldots,\BFc_{\ell}\in\mathbb{R}^n$,
a nonempty polytope
$\mathcal P=\{\BFx\in\mathbb R^n:\BFA\BFx\le\BFb\}$,
where $\BFA\in\mathbb R^{m\times n}$ and $\BFb\in\mathbb R^m$,
and a nonempty convex parameter domain
$\BFLambda\subseteq\mathbb{R}^{\ell}$.

Define the affine map
\[
\BFc:\mathbb{R}^{\ell}\to\mathbb{R}^n,
\qquad
\BFc(\BFlambda)
:=
\BFc_0+\sum_{i=1}^{\ell}\lambda_i\BFc_i.
\]
We consider the parametric linear program
\begin{equation}\label{eq:phi-def}
\phi(\BFlambda)
:=
\max\left\{
\BFc(\BFlambda)^\top\BFx:
\BFx\in\mathcal P
\right\}.
\end{equation}
We call the function $\phi:\BFLambda\to\mathbb R$ the \emph{value function} of the parametric problem.

As $\BFlambda$ varies, the optimal face of $\mathcal P$ may change.
Informally, the parameter domain $\BFLambda$ is subdivided into finitely
many \emph{critical regions}: full-dimensional convex subsets of $\BFLambda$
such that, at all parameter values in the relative interior of a region, the
set of optimal solutions is the same face of $\mathcal P$.
Selecting one optimal vertex for each critical region yields a set of
vertices of $\mathcal P$ that contains an optimal solution for every
$\BFlambda\in\BFLambda$; formal definitions are given in
Section~\ref{sec:basic-results}. When $\ell=1$ and $\dim\BFLambda=1$, the
critical regions are intervals, and the boundary points between consecutive
critical regions are called \emph{breakpoints} of the value function. %

From a computational perspective, a variety of general-purpose algorithms have been developed for parametric optimization (see, e.g.,~\cite{EisnerSeverance1976RecordSegmentation,GalNedoma1972MLP}). In general, the running time of these algorithms depends on the number of critical regions of the problem.
Therefore, bounding the number of critical regions is central to both theoretical understanding and algorithmic complexity.
Unfortunately, the number of critical regions can grow exponentially with the
number of variables, even in the single-parameter
case~\cite{Murty1980ComputationalComplexityParametricLP,Carstensen1983MP},
and superpolynomially already for basic combinatorial optimization problems
such as the single-parameter shortest-path
problem~\cite{Carstensen1983,MulmuleyShah2001LowerBoundShortestPath}.

Most existing upper bounds on the number of critical regions concern structured problems with a single
parameter, such as matroid and spanning tree
problems~\cite{gusfield1980,Dey1998PlanarKSets,Eppstein1998GeometricLowerBoundsParametricMatroid,Tokuyama2000CombinatoricsArrangementsParametricMatroids},
optimization over greedy-like polytopes and the
hypercube~\cite{HrubesYehudayoff2021}, shortest
paths~\cite{gusfield1980,Correa2017}, and maximum
flows~\cite{AraiUenoKajitani1993GeneralizationParametricMaxFlow,Scutella2007NoteParametricMaximumFlowReoptimization}.
Upper bounds for several parameters are much less developed; they include
results for binary integer problems with two parameters in Carstensen's thesis~\cite{Carstensen1983}
and for matroids~\cite{Onn2003ConvexMatroid,Seipp2013AdjacencyCardinality,HausbrandtRuzika2025};
see Section~\ref{sec:lit review}.

\paragraph{Our contributions.}
The main contribution of this paper is to derive upper bounds on the number of critical regions in multi-parametric linear optimization.
Our bounds exploit geometric structure of the underlying polytope and are obtained using tools from discrete geometry and integer programming.

We first study polytopes with few distinct edge directions, a class that has been widely studied in combinatorial optimization (see, e.g.,
\cite{OnnRothblum2004ConvexCombinatorialOptimization,OnnRothblumTangir2005}).
Our bound for this class builds on the result of Onn and
Rothblum~\cite{OnnRothblum2004ConvexCombinatorialOptimization} that the
zonotope generated by the edge directions of a polytope refines its normal
fan. Our bound is stated in the parameter space and holds for an arbitrary
convex parameter domain; it counts only the hyperplanes that are relevant to
that domain.

Formally, let $\ell^*:=\dim\{\BFc(\BFlambda):\BFlambda\in\BFLambda\}$, and let $D:=\{\BFd_1,\ldots,\BFd_t\}\subseteq\mathbb R^n$ be a set of vectors
that contains a direction of every edge of $\mathcal P$.
For a vector $\BFz\in\mathbb R^n$, let
\begin{equation}\label{eq:hyperplane}
H_{\BFz}
:=
\left\{
\BFlambda\in\mathbb R^\ell:
\BFc(\BFlambda)^\top\BFz=0
\right\}
\end{equation}
be the set of parameter values at which $\BFc(\BFlambda)$ is orthogonal to
$\BFz$.
We call $H_{\BFz}$ \emph{relevant} if it cuts through the parameter domain,
that is, if it meets the relative interior of $\BFLambda$ but does not contain
$\BFLambda$ (Definition~\ref{def:relevant-hyperplane}). Only relevant
hyperplanes can separate critical regions.
Let $\mathcal H^*$ denote the collection of distinct relevant hyperplanes
among $H_{\BFd_1},\ldots,H_{\BFd_t}$, and let
$\tau:=|\mathcal H^*|$.

\begin{theorem}
\label{t:few-edge-directions}
The number of critical regions is at most
\[
\sum_{i=0}^{\ell^*}\binom{\tau}{i},
\]
and this bound is attained by suitable zonotopes with
$\BFLambda=\mathbb R^\ell$.
\end{theorem}
A consequence of the above theorem is that, if $\mathcal{P}\subseteq\mathbb R^n$ is a
matroid base polytope, a polymatroid, or a greedy-like polytope in the sense of
Hrube{\v s} and Yehudayoff~\cite{HrubesYehudayoff2021}, then the number of critical
regions is $O(n^{2\ell^*})$ for fixed $\ell^*$.
This holds for every convex domain $\BFLambda$, and it recovers known
bounds of the same order: for matroids and box domains, the bound of
Hausbrandt and Ruzika~\cite{HausbrandtRuzika2025}, and, for spanning trees,
the bound on the number of extreme supported points with $\ell+1$
objectives~\cite{CorreiaPaqueteFigueira2021,Seipp2013AdjacencyCardinality}.
Another consequence is that, if $\mathcal{P}$ can be represented as the intersection of a zonotope generated by $t$ vectors and $s$ additional halfspaces, then the number of critical regions is
$O\bigl(t^{(s+1)\ell^*}\bigr)$, which is polynomial in $t$ for fixed $\ell^*$
and $s$. For $\ell=\ell^*=1$, Theorem~\ref{t:few-edge-directions} recovers the
bounds of Hrube{\v s} and Yehudayoff for the hypercube and for greedy-like
polytopes, and it extends bounds of this type to several parameters.

Second, we consider the setting where $\mathcal{P}$ is a lattice polytope in
$[0,K]^n$ for some $K\in\mathbb{Z}_{\ge 0}$ and
$\BFc_0,\BFc_1,\ldots,\BFc_\ell\in\mathbb{Z}^n$, which was studied by Carstensen for $K=1$ and one parameter~\cite{Carstensen1983MP}, and for two parameters in her thesis~\cite{Carstensen1983}.
Let $\mathcal{L}=\operatorname{span}\{\BFc_1,\ldots,\BFc_\ell\}\cap\mathbb{Z}^n$,
which is a lattice of rank at most $\ell$.
If $\operatorname{rank}(\mathcal{L})<\ell$, the effective number of parameters reduces
accordingly, so without loss of generality we may assume $\mathcal{L}$ has rank $\ell$.
Let $B_1(\BFzero,r)$ denote the open ball of radius $r>0$ centered at the origin
in the $\|\cdot\|_1$ norm.
\begin{theorem}
\label{t:lattice-bound}
If $\mathcal{P}\subseteq[0,K]^n$ is a lattice polytope with $K\in\mathbb{Z}_{\ge 0}$
and $\BFc_0,\BFc_1,\ldots,\BFc_\ell\in\mathbb{Z}^n$, then the number of critical regions is at most
$\prod_{i=1}^{\ell}\left(K\,\lambda_i(\mathcal{L})+1\right)$,
where $\lambda_i(\mathcal{L})$ is the infimum of all $r>0$ such that
$\mathcal{L}\cap B_1(\BFzero,r)$ contains $i$ linearly independent lattice vectors.
\end{theorem}
Theorem~\ref{t:lattice-bound} refines and extends upper bounds of
Carstensen~\cite{Carstensen1983MP,Carstensen1983} for $0/1$ problems ($K=1$) with integer
objectives and one or two parameters. As in her work, the number of critical
regions is controlled by the size of the objective coefficients. Our bound,
however, holds for any number of parameters and for lattice polytopes in
$[0,K]^n$. More importantly, it depends on the objectives only through the
lattice $\mathcal L$ that they span, and not on the particular vectors
$\BFc_1,\ldots,\BFc_\ell$ chosen to describe it,
thus it can be much smaller
than a bound in terms of $\|\BFc_1\|,\ldots,\|\BFc_\ell\|$. %
The successive minima can be computed by
mixed-integer linear programs with $\ell$ integer variables, hence in
polynomial time for fixed $\ell$.

Finally, the structures underlying both bounds yield offline--online
algorithms for repeated parameter queries: after a preprocessing, an optimal
solution for a given parameter value is returned without solving a linear
optimization problem over $\mathcal P$. For fixed $\ell$, a query takes
$O(\log\tau)$ time for polytopes with few edge directions, by point location
in the arrangement of the relevant hyperplanes, and
$O\bigl(\log\prod_{i=1}^{\ell}(K\lambda_i(\mathcal L)+1)\bigr)$ time for
lattice polytopes, by ray shooting in the upper envelope of candidate affine
functions.

Our results demonstrate that multi-parametric linear optimization admits
efficient algorithms for structured polytopes, including polytopes with few
edge directions and lattice polytopes with short objective vectors.
From a broader perspective, our work identifies large and natural classes of
structured problems that are tractable in the multi-parameter case, and it
treats previously scattered results within a common geometric
framework.
\paragraph{Organization.}
The remainder of the paper is organized as follows.
Section~\ref{sec:basic-results} introduces notation and basic geometric tools.
Section~\ref{sec:Polytope with few edge directions} proves the bounds for
polytopes with few edge directions and discusses consequences for structured
polytopes. Section~\ref{sec:lattice-polytope} develops the lattice-based bounds.
Finally, Section~\ref{sec:offline-online} describes offline--online query
algorithms for the two classes of polytopes.

\section{Related work}
\label{sec:lit review}

We refer to the survey of Nemesch, Ruzika, Thielen, and
Wittmann~\cite{NemeschRuzikaThielenWittmann2025SurveyLP} for a comprehensive
overview of linear parametric optimization and to
Ehrgott~\cite{Ehrgott2005Multicriteria} for multi-objective optimization. We
review here the work that is most closely related to ours.

Algorithms for one
parameter~\cite{GassSaaty1955Parametric,EisnerSeverance1976RecordSegmentation,AdlerMonteiro1992GeometricViewParametricLP}
and for several
parameters~\cite{GalNedoma1972MLP,BorelliBemporadMorari2003MPLP,FernandezBaca1990SpaceSweepParametricOptimization,FernandezBacaSrinivasan1991MinimizationDiagramTwoParameter}
output the critical regions explicitly, so their running time is at least
linear in the number of critical regions. For instance, for one parameter, the method of Eisner
and Severance solves between $2B-1$ and $3B-2$ optimization problems over
$\mathcal P$, where $B$ is the number of critical
regions~\cite{NemeschRuzikaThielenWittmann2025SurveyLP}.

This number can be very large. Already for one parameter, the number of
breakpoints can be exponential in the number of variables:
Murty~\cite{Murty1980ComputationalComplexityParametricLP} constructed linear
programs with $k$ variables and $2k$ constraints that have $2^k-1$
breakpoints (his instances have a parametric right-hand side, and linear
programming duality turns them into instances with a parametric objective).
The number of breakpoints remains exponential for $0/1$ polytopes
described by totally unimodular systems with integral right-hand side: the
parametric minimum cut problem on a graph $G=(V,E)$ with nonnegative weights
can have $2^{\Omega(|V|)}$
breakpoints~\cite{Carstensen1983,Mulmuley1999LowerBoundsParallel}.
Even for shortest paths, the number of breakpoints can be
$|V|^{\Omega(\log|V|)}$, which is
superpolynomial~\cite{Carstensen1983,MulmuleyShah2001LowerBoundShortestPath},
also for planar graphs~\cite{GajjarRadhakrishnan2019ParametricShortestPathsPlanar}.
Smaller bounds
therefore require additional structure.

For a single parameter, two kinds of structure have led to good upper bounds.
The first is the combinatorial structure of the feasible region. For shortest
paths, the lower bound above is essentially tight: in graphs without cycles of
negative cost, Gusfield~\cite{gusfield1980} proved that there are at most
$|V|^{\log|V|+O(1)}$ breakpoints, and for series--parallel graphs Correa et
al.~\cite{Correa2017} obtained a bound that is linear in $|E|$. For minimum-weight
bases of a matroid with ground set $E$ and rank $r$, which include minimum
spanning trees, there are
$O(|E|\min\{r,|E|-r\}^{1/3})$
breakpoints~\cite{Dey1998PlanarKSets,Eppstein1998GeometricLowerBoundsParametricMatroid},
and this order is attained for general
matroids~\cite{Eppstein1998GeometricLowerBoundsParametricMatroid,Tokuyama2000CombinatoricsArrangementsParametricMatroids}; for
spanning trees, the best known lower bound is
$\Omega(|E|\log|V|)$~\cite{Eppstein2023StrongerLowerBoundParametricMST}.
For parametric maximum flow, if nesting properties of the minimum cuts
hold, they yield $O(|V|)$
breakpoints~\cite{AraiUenoKajitani1993GeneralizationParametricMaxFlow,Scutella2007NoteParametricMaximumFlowReoptimization}.
Hrube{\v s} and Yehudayoff~\cite{HrubesYehudayoff2021} related the number of
breakpoints to geometric properties of the feasible polytope, namely the number
of vertices of its two-dimensional projections, and showed that it is at most
$n$ for the hypercube $[0,1]^n$ and at most $\binom n2$ for greedy-like
polytopes. The
second kind of structure is integrality. For $0/1$ problems with integer
objectives, Carstensen~\cite{Carstensen1983MP} showed that the number of
breakpoints is at most of order $n$ times the largest absolute value of the
objective coefficients, independently of the feasible region. All these
results concern a single parameter.

Much less is known for several parameters, and some bounds
come from a connection with multi-objective optimization: the extreme supported nondominated
points of a problem with $\ell+1$ linear objectives correspond to the
optimal solutions of the weighted problems~\eqref{eq:phi-def} with
$\BFLambda=\mathbb R^\ell_{>0}$~\cite{Ehrgott2005Multicriteria}. For matroids
with ground set $E$, the number of critical regions is
$O(|E|^{2\ell})$~\cite{Seipp2013AdjacencyCardinality,CorreiaPaqueteFigueira2021,HausbrandtRuzika2025}.
For uniform
matroids, sharper bounds follow from bounds on
$k$-sets~\cite{ZivaljevicVrecica1992ColoredTverberg,SharirSmorodinskyTardos2001kSets}.
For shortest paths, Chillara, Gajjar, and
Raja~\cite{ChillaraGajjarRaja2026ShortestPathsLinear} recently showed that the
number of distinct optimal paths is $|V|^{O(\ell\log|V|)}$, and that this bound
is attained. When the feasible region is a hypercube, Schulze, Klamroth, and
Stiglmayr~\cite{SchulzeKlamrothStiglmayr2019ExtremeSupported} bounded the
number of extreme supported solutions by counting the cells of a hyperplane
arrangement. Finally, in her thesis, Carstensen~\cite{Carstensen1983}
extended her bound for $0/1$ problems with integer objectives to two
parameters.

Our bound for polytopes with few edge directions builds on a line of work in
which edge directions control the complexity of projections and Minkowski
sums of polytopes. Gritzmann and Sturmfels~\cite{GritzmannSturmfels1993}
bounded the number of faces of a Minkowski sum by that of the zonotope
generated by its edge directions. Onn and
Schulman~\cite{OnnSchulman2001VectorPartition} and Onn and
Rothblum~\cite{OnnRothblum2004ConvexCombinatorialOptimization} used such
zonotopes to solve convex combinatorial optimization problems in polynomial
time when the number of edge directions is polynomially bounded; in
particular, Onn and Rothblum proved that the normal fan of the zonotope
refines the normal fan of the polytope. These ideas were applied to matroids
by Onn~\cite{Onn2003ConvexMatroid} and to network flow polyhedra by Onn,
Rothblum, and Tangir~\cite{OnnRothblumTangir2005}. More recently, Scott and
Geunes~\cite{ScottGeunes2025NormalFanProjection} projected normal fans to
minimize low-rank quasiconcave functions over a polytope. As we discuss in
Section~\ref{sec:Polytope with few edge directions}, the case
$\BFLambda=\mathbb R^\ell$ of Theorem~\ref{t:few-edge-directions} is
closely connected to these results. Our contribution in this direction is a
formulation in the parameter space that applies to every convex domain and
counts only the hyperplanes relevant to it.

The number of critical regions also determines the cost of computing
all optimal solutions in advance: in explicit model predictive control, an
optimal solution is stored for each critical region and, for a given
parameter, retrieved online by locating the parameter among the
regions~\cite{BorelliBemporadMorari2003MPLP,TondelJohansenBemporad2003BinarySearchTree,BaoticBorrelliBemporadMorari2008,JonesGriederRakovic2006}.
The
structures in Section~\ref{sec:offline-online} also consist of a preprocessing
step and an online query, but neither step uses a multiparametric solver or
requires the critical regions; instead, the preprocessing exploits the edge
directions or the integral vertices of $\mathcal P$. For polytopes with few
edge directions, the arrangement of the relevant hyperplanes is determined by
the edge directions and the objectives alone, and it can be preprocessed with
standard point-location structures for hyperplane arrangements; since this
arrangement may be finer than the subdivision into critical regions, the price
is a larger structure. For lattice polytopes, we also evaluate the
optimal value as a maximum of affine functions obtained from
the lattice structure of $\mathcal P$.

In summary, the lower bounds above show that polynomial bounds on the number
of critical regions require structure. For several parameters, the known polynomial
bounds mostly address specific combinatorial problems or $0/1$ problems with
two parameters. We give bounds for two broad
classes of polytopes and an arbitrary convex parameter domain. For polytopes
with few edge directions, the bound depends only on the hyperplanes relevant
to the domain and recovers the matroid bounds above. For lattice polytopes,
we refine and extend Carstensen's bounds to any number of parameters and give
a form that depends on the objectives only through the lattice they span.
Both bounds come with explicit structures that support parameter queries.

\section{Basic properties and general assumptions}
\label{sec:basic-results}
For any set $S\subseteq\mathbb{R}^{\ell}$, we write
$\BFc(S):=\{\BFc(\BFlambda):\BFlambda\in S\}$, and we denote by
$\operatorname{aff}S$, $\operatorname{int}S$ and $\operatorname{ri}S$ the
affine hull, the interior and the relative interior of $S$. The dimension of a
convex set $S$ is $\dim S:=\dim\operatorname{aff}S$, and $S$ is
full-dimensional if $\dim S=\ell$.  Let $\mathcal F$ denote the collection of nonempty faces of the polytope $\mathcal P$. For each
$F\in\mathcal F$, define the set of parameter assignments under which every
point in $F$ is optimal:
\begin{equation}\label{eq:region-def}
R_{\mathcal P}(F)
:=
\Bigl\{
\BFlambda\in\BFLambda:
\BFc(\BFlambda)^\top\BFy
\ge
\BFc(\BFlambda)^\top\BFx,\
\forall\,\BFy\in F,\ \BFx\in\mathcal P
\Bigr\}.
\end{equation}
When the polytope is clear from the context, we write $R(F)$ instead of
$R_{\mathcal P}(F)$.
We first record several basic properties of the regions $R(F)$. Each set $R(F)$ is convex, since it is the
intersection of $\BFLambda$ with halfspaces.
Propositions~\ref{pro:constant-optimal-face-on-ri}
and~\ref{pro:face-tie-equality} and
Lemma~\ref{lem:subdivision} below are standard facts of multiparametric linear
programming (see, e.g.,~\cite{Gal1995PostoptimalAnalyses2ed,BorelliBemporadMorari2003MPLP}).
For completeness, their proofs are given in the Appendix.

\begin{proposition}
\label{pro:constant-optimal-face-on-ri}
For a given region $R(F)$, let
$\BFlambda_0\in\operatorname{ri}R(F)$, and define
$F_0:=\argmax_{\BFx\in\mathcal P}
\BFc(\BFlambda_0)^\top\BFx$.
Then $F\subseteq F_0$ and $R(F)=R(F_0)$.
Consequently, the maximal optimal face is constant throughout
$\operatorname{ri}R(F)$.
\end{proposition}

In words, a region $R(F)$ does not change if $F$ is replaced by the largest
face that is optimal at a relative interior point of the region. As a
consequence, the set of optimal solutions is the same at every point of
$\operatorname{ri}R(F)$; only on the relative boundary of $R(F)$ can the
optimal face become larger.

We focus on full-dimensional regions, and since different faces may
define the same full-dimensional region, we associate each such region with
its maximal optimal face.

\begin{definition}[Critical regions]\label{def:critical-region}
We call $R(F)$ a \textbf{critical region} if it is full-dimensional in
$\BFLambda$, that is,
\[
\dim R(F)=\dim \BFLambda,
\] and $F = \argmax_{\BFx\in \mathcal{P}}\BFc(\BFlambda_0)^\top\BFx$ for some $\BFlambda_0 \in \operatorname{ri}R(F)$.
\end{definition}

By Proposition~\ref{pro:constant-optimal-face-on-ri}, if $R(F)$ is a
critical region, then $F=\argmax_{\BFx\in\mathcal P}\BFc(\BFlambda)^\top\BFx$
for every $\BFlambda\in\operatorname{ri}R(F)$. In particular, a critical region
determines its face.

\begin{proposition}\label{pro:face-tie-equality}
If $R(F)$ is a critical region, then
$\BFc(\BFlambda)^\top\BFx_1=\BFc(\BFlambda)^\top\BFx_2$ for all
$\BFx_1,\BFx_2\in F$ and all $\BFlambda\in\BFLambda$.
\end{proposition}

The critical regions induce a convex subdivision of the parameter domain
$\BFLambda$, in the following sense.

\begin{lemma}\label{lem:subdivision}
The critical regions cover $\BFLambda$, and the intersection of two
distinct critical regions has dimension less than $\dim\BFLambda$. In
particular, distinct critical regions have disjoint relative interiors.
\end{lemma}

By Lemma~\ref{lem:subdivision}, every parameter value lies in a critical region, and every
point of the associated face is optimal there. It therefore suffices to
consider critical regions.

We close this section by discussing the scope of our setting.
Although we formulate the problem over a polytope, our results also apply to
a pointed polyhedron $\mathcal P$ over which the optimum is finite for every
$\BFlambda\in\BFLambda$: adding halfspaces that are strictly satisfied by all
vertices of $\mathcal P$ yields a polytope that has the same critical
regions as $\mathcal P$~\cite{DadushHaehnle2016ShadowSimplex}. This polytope, however, may have more edge directions than
$\mathcal P$, and it need not be a lattice polytope even if $\mathcal P$ is.

Linear optimization problems with a parametric right-hand side,
\[
\max\{\,\BFc^{\top}\BFx:\ \BFx\in \mathcal{P}(\BFlambda)\,\},
 \text{ where }
\mathcal{P}(\BFlambda) :=\{\BFA\BFx \le \BFb +\BFF\BFlambda \},
\]
can also be treated in our setting by duality. The dual feasible region is
fixed, while its objective depends affinely on $\BFlambda$. If this
feasible region is unbounded, the LP-equivalent reduction above can be
applied for parameter values with finite optimum.

\section{Polytopes with few edge directions}\label{sec:Polytope with few edge directions}

In this section we prove Theorem~\ref{t:few-edge-directions}, which bounds the
number of critical regions when the feasible region $\mathcal P$ has few edge
directions. As a consequence, we obtain polynomial bounds
for matroids, polymatroids, and zonotopes intersected with few halfspaces
(Corollaries~\ref{cor:special-polytopes}
and~\ref{cor:zonotope-plus-halfspaces}). The proof relates the edge directions of $\mathcal P$ to an arrangement of
hyperplanes in the parameter space, which can be computed explicitly before any
optimization over $\mathcal P$ is carried out; this arrangement is also the
structure exploited by the query algorithms of Section~\ref{sec:offline-online}.

The approach follows a classical line of work in which the edge directions of a
polytope control its combinatorics through the zonotope they generate.
Gritzmann and Sturmfels bound the number of faces of a Minkowski sum of
polytopes by that of the zonotope generated by their edge
directions~\cite{GritzmannSturmfels1993}.
Onn and Rothblum prove that the normal fan of the zonotope generated by any
set containing a direction of every edge of a polytope refines the normal fan
of the polytope~\cite{OnnRothblum2004ConvexCombinatorialOptimization}.
They also prove that every edge direction of a linear image of a
polytope is the image of an edge direction of the
polytope~\cite{OnnRothblum2004ConvexCombinatorialOptimization}; for
matroids, see also Onn~\cite{Onn2003ConvexMatroid}. When
$\BFLambda=\mathbb R^\ell$, applying these two results to the projection
$\BFx\mapsto(\BFc_0^\top\BFx,\BFc_1^\top\BFx,\ldots,\BFc_\ell^\top\BFx)$,
restricting to the slice $\{(1,\BFlambda):\BFlambda\in\mathbb R^\ell\}$, and
invoking Buck's bound on hyperplane arrangements (see~\eqref{eq:buck} below) gives a bound of the
same order as Theorem~\ref{t:few-edge-directions}.
Scott and Geunes~\cite{ScottGeunes2025NormalFanProjection} use the same structure for
low-rank optimization, working with the projected normal fan in the space of
objective vectors.

Instead of working in the space of objective vectors, we work directly in the
parameter space. Each edge direction $\BFd$ of $\mathcal P$ defines the set
$H_{\BFd}$ in~\eqref{eq:hyperplane} of parameter values $\BFlambda$ at which
$\BFc(\BFlambda)$ is orthogonal to $\BFd$. On each cell of the arrangement formed by these sets, the
sign of $\BFc(\BFlambda)^\top\BFd$ is constant for every edge direction, and
we show that the arrangement refines the subdivision of the parameter domain
into critical regions. Working with this arrangement
in the parameter space has two consequences that distinguish our bound. The
first is that only the hyperplanes that cut through the parameter domain
matter: a hyperplane $H_{\BFd}$ that does not meet the relative interior of
$\BFLambda$, or contains $\BFLambda$, cannot separate critical regions. The
bound therefore adapts to restricted domains, such as boxes or sets of
nonnegative weights, whereas the projection argument above counts all
hyperplanes. The second is that the bound depends only on the dimension
$\ell^*$ of the set of objective vectors $\BFc(\BFLambda)$, which also covers
parameter domains that are not full-dimensional. We now make both precise, starting with relevant
hyperplanes.

\begin{definition}[Relevant hyperplane]
\label{def:relevant-hyperplane}
Let $\BFz\in\mathbb R^n$. We call the set $H_{\BFz}$
in~\eqref{eq:hyperplane} \emph{relevant} to the parameter domain
$\BFLambda$ if
$H_{\BFz}\cap\operatorname{ri}\BFLambda\neq\emptyset$ and
$\BFLambda\nsubseteq H_{\BFz}$.
\end{definition}

For the second, we describe the parametric problem using the
smallest possible parameter dimension. This removes redundant parameters
and improves the bounds below, which depend on the parameter dimension.
We formalize this reduction in the following lemma.

\begin{lemma}
\label{lem:parameter-space-reductions}
Let $\ell^*:=\dim\BFc(\BFLambda)$. There exist a full-dimensional convex
set $\widetilde{\BFLambda}\subseteq\mathbb R^{\ell^*}$, vectors
$\widetilde{\BFc}_0,\widetilde{\BFc}_1,\ldots,\widetilde{\BFc}_{\ell^*}\in\mathbb R^n$
with $\widetilde{\BFc}_1,\ldots,\widetilde{\BFc}_{\ell^*}$ linearly independent,
and an affine map $\rho$ with $\rho(\BFLambda)=\widetilde{\BFLambda}$ such that
$\BFc(\BFlambda)=\widetilde{\BFc}(\rho(\BFlambda))$ for all
$\BFlambda\in\BFLambda$, where
$\widetilde{\BFc}(\BFmu):=\widetilde{\BFc}_0+\sum_{i=1}^{\ell^*}\mu_i\widetilde{\BFc}_i$.
Moreover, $R(F)\mapsto\rho\bigl(R(F)\bigr)$ is a one-to-one correspondence
between the critical regions of the original problem and those of the problem
with objective $\widetilde{\BFc}(\BFmu)$ and parameter domain
$\widetilde{\BFLambda}$, with the same associated faces, and, for every
$\BFz\in\mathbb R^n$, the set $H_{\BFz}$ is relevant to $\BFLambda$ if and only
if $\{\BFmu:\widetilde{\BFc}(\BFmu)^\top\BFz=0\}$ is relevant to
$\widetilde{\BFLambda}$.
\end{lemma}

For instance, if $\BFc_2=2\BFc_1$, then
$\BFc(\BFlambda)=\BFc_0+(\lambda_1+2\lambda_2)\BFc_1$, and the reduced problem
has the single parameter $\mu=\lambda_1+2\lambda_2$.

The proof of Lemma~\ref{lem:parameter-space-reductions} is given in the Appendix.
Since the bounds of this section depend only on the number of critical
regions and on the relevant hyperplanes, Lemma~\ref{lem:parameter-space-reductions}
allows us to assume, without loss of generality, that $\ell=\ell^*$. This reduction may merge distinct relevant hyperplanes, so their
number can only decrease; hence the bounds also hold for the original
problem. Thus,
throughout the rest of this section, $\BFLambda\subseteq\mathbb R^\ell$ is
full-dimensional and $\BFc_1,\ldots,\BFc_\ell$ are linearly independent, so that
$\BFlambda\mapsto\BFc(\BFlambda)$ is injective.
We first describe the critical regions through the normal fan of the
feasible polytope (Lemma~\ref{lem:critical-normal-cells}). We then establish
the bound for zonotopes, whose normal fan is explicit
(Theorem~\ref{thm:zonotope}), and finally extend it to general polytopes
through normal-fan refinement (Theorem~\ref{t:few-edge-directions}).

The critical regions have a simple description in terms of normal
fans. Let $Q\subseteq\mathbb R^n$ be a nonempty polytope.
For a nonempty
face $F$ of $Q$, we use the relatively open normal cone
$N_Q(F):=\{\BFc\in\mathbb R^n:\ F=\argmax_{\BFx\in Q}\BFc^\top\BFx\}$,
that is, the set of objective vectors for which $F$ is exactly the set of
optimal solutions. These cones partition $\mathbb R^n$, and together they
form the normal fan $\mathcal N(Q)$ of $Q$.

\begin{lemma}
\label{lem:critical-normal-cells}
Consider~\eqref{eq:phi-def} with a nonempty polytope $Q$ in place of
$\mathcal P$, and let $F$ be a nonempty face of $Q$. Then $R(F)$ is a critical region if and only if
\[
\BFc(\operatorname{int}R(F))
=
\operatorname{ri}\BFc(\BFLambda)\cap N_Q(F)
\quad
\text{and}
\quad
\dim\bigl(\operatorname{ri}\BFc(\BFLambda)\cap N_Q(F)\bigr)=\ell.
\]
\end{lemma}

In words, Lemma~\ref{lem:critical-normal-cells} says that the critical regions
are obtained by intersecting the normal fan of $Q$ with the set of objective
vectors $\BFc(\BFLambda)$, keeping the full-dimensional pieces, and pulling
them back to the parameter space through the injective map
$\BFlambda\mapsto\BFc(\BFlambda)$. The proof of
Lemma~\ref{lem:critical-normal-cells} is given in the Appendix.

A \emph{zonotope} generated by vectors $\BFg_1,\ldots,\BFg_t\in\mathbb R^n$ is a
polytope of the form
$\mathcal Z=\{\BFx_0+\sum_{j=1}^t\mu_j\BFg_j:\ 0\le\mu_j\le1,\ j=1,\ldots,t\}$
with $\BFx_0\in\mathbb R^n$, that is, an affine image of the cube $[0,1]^t$. We
will also use the following classical bound, due to
Buck~\cite{Buck1943PartitionSpace} (see also~\cite{matousek2002lectures}): an
arrangement of $k$ affine hyperplanes in $\mathbb R^d$ has at most
\begin{equation}\label{eq:buck}
\sum_{i=0}^{d}\binom{k}{i}
\end{equation}
full-dimensional cells, with equality when the hyperplanes are in general
position. Here, if the hyperplanes are
$\{\BFlambda\in\mathbb R^d: h_i(\BFlambda)=0\}$, $i=1,\ldots,k$, for affine
functions $h_1,\ldots,h_k$, a \emph{full-dimensional cell} of the arrangement
is a nonempty set of the form
$\{\BFlambda\in\mathbb R^d:\ \sigma_ih_i(\BFlambda)>0,\ i=1,\ldots,k\}$
with $(\sigma_1,\ldots,\sigma_k)\in\{-1,1\}^k$. In particular, each $h_i$
has a constant nonzero sign on each full-dimensional cell.

The normal fan of a zonotope is explicit. This is a standard fact
(see~\cite{ziegler1995lectures}); we include a short proof for
completeness. For $\BFc\in\mathbb R^n$, let
$\BFsigma(\BFc):=\bigl(\operatorname{sign}(\BFc^\top\BFg_1),\ldots,
\operatorname{sign}(\BFc^\top\BFg_t)\bigr)\in\{-1,0,1\}^t$.

\begin{lemma}\label{lem:zonotope-fan}
Let $\mathcal Z\subseteq\mathbb R^n$ be a zonotope generated by
$\BFg_1,\ldots,\BFg_t$. For every nonempty face $F$ of $\mathcal Z$ there is
$\BFsigma^F\in\{-1,0,1\}^t$ such that
\[
N_{\mathcal Z}(F)=\bigl\{\BFc\in\mathbb R^n:\ \BFsigma(\BFc)=\BFsigma^F\bigr\}.
\]
Equivalently, two vectors $\BFc,\BFc'\in\mathbb R^n$ belong to the same normal
cone of $\mathcal Z$ if and only if $\BFsigma(\BFc)=\BFsigma(\BFc')$.
\end{lemma}

\begin{proof}
Write
$\mathcal Z=\{\BFx_0+\sum_{j=1}^t\mu_j\BFg_j:\ \BFmu\in[0,1]^t\}$ and let
$\BFc\in\mathbb R^n$. Since
$\BFc^\top(\BFx_0+\sum_{j=1}^t\mu_j\BFg_j)
=\BFc^\top\BFx_0+\sum_{j=1}^t(\BFc^\top\BFg_j)\mu_j$ and each
$\mu_j\in[0,1]$ can be chosen independently, the set of optimal solutions
for $\BFc$ consists of the points $\BFx_0+\sum_{j=1}^t\mu_j\BFg_j$ with
$\mu_j=1$ if $\BFc^\top\BFg_j>0$, $\mu_j=0$ if $\BFc^\top\BFg_j<0$, and
$\mu_j\in[0,1]$ if $\BFc^\top\BFg_j=0$. In particular, this set depends only
on $\BFsigma(\BFc)$, so vectors with the same sign vector belong to the same
normal cone.
Conversely, let $\BFc,\BFc'\in N_{\mathcal Z}(F)$. If
$\BFc^\top\BFg_j=0$, choose an optimal solution
$\BFx=\BFx_0+\sum_k\mu_k\BFg_k$ for $\BFc$ with $\mu_j=0$, which is possible
because $\mu_j$ is free. The point $\BFx+\BFg_j$, obtained by setting
$\mu_j=1$, also lies in $\mathcal Z$ and has the same value
$\BFc^\top\BFx$, so it is optimal for $\BFc$ as well. Thus
$\BFx,\BFx+\BFg_j\in F$. Since $F$ is also the set of optimal solutions for
$\BFc'$, the two points have the same value under $\BFc'$, that is,
$\BFc'^\top\BFg_j=0$.
By symmetry, $\BFsigma(\BFc)$ and
$\BFsigma(\BFc')$ have the same zero entries. Moreover, $N_{\mathcal Z}(F)$
is convex: a point is optimal for a convex combination of $\BFc$ and $\BFc'$
if and only if it is optimal for both, that is, if and only if it lies in
$F$. Hence, if $\BFc^\top\BFg_j>0>\BFc'^\top\BFg_j$ for some $j$, some point
$\BFc''$ of the segment $[\BFc,\BFc']\subseteq N_{\mathcal Z}(F)$ would
satisfy $\BFc''^\top\BFg_j=0$, while $\BFc^\top\BFg_j\neq0$, contradicting
what we have just shown. Therefore $\BFsigma(\BFc)=\BFsigma(\BFc')$.
\end{proof}

\begin{theorem}
\label{thm:zonotope}
Let $\mathcal Z\subseteq\mathbb R^n$ be a zonotope generated by the vectors
$\BFg_1,\ldots,\BFg_t$. For each $j=1,\ldots,t$, write
$H_j:=H_{\BFg_j}$, as in~\eqref{eq:hyperplane}.
Let
\[
\mathcal H^*
:=
\left\{
H_j:
H_j\text{ is relevant to }\BFLambda
\right\},
\qquad
\tau:=|\mathcal H^*|.
\]
Then the number of critical regions for the parametric optimization problem
over $\mathcal Z$ is at most
\[
\sum_{i=0}^{\ell}\binom{\tau}{i}.
\]
This bound is attained when $\BFLambda=\mathbb R^\ell$ and the $\tau$
hyperplanes in $\mathcal H^*$ are in general position.
\end{theorem}

\begin{proof}
Let $F$ be a face of $\mathcal Z$ such that $R(F)$ is a critical
region. By Lemma~\ref{lem:critical-normal-cells} with $Q=\mathcal Z$,
$\BFc(\operatorname{int}R(F))=\operatorname{ri}\BFc(\BFLambda)\cap N_{\mathcal Z}(F)$.
Since $\BFlambda\mapsto\BFc(\BFlambda)$ is injective and
$\BFc(\operatorname{int}\BFLambda)=\operatorname{ri}\BFc(\BFLambda)$, this means
that a point $\BFlambda\in\operatorname{int}\BFLambda$ belongs to
$\operatorname{int}R(F)$ if and only if $\BFc(\BFlambda)\in N_{\mathcal Z}(F)$.
By Lemma~\ref{lem:zonotope-fan}, $N_{\mathcal Z}(F)=\{\BFc:\BFsigma(\BFc)=\BFsigma^F\}$, and
therefore
\begin{equation}\label{eq:zonotope-region}
\operatorname{int}R(F)
=
\bigl\{\BFlambda\in\operatorname{int}\BFLambda:\
\operatorname{sign}\bigl(\BFc(\BFlambda)^\top\BFg_j\bigr)=\sigma^F_j,\
j=1,\ldots,t\bigr\}.
\end{equation}
In other words, the critical regions are determined by the signs of
$\BFc(\BFlambda)^\top\BFg_j$, that is, by the position of $\BFlambda$
relative to the hyperplanes $H_1,\ldots,H_t$.

\begin{claim}\label{cl:cell}
If $R(F)$ is a critical region, then $\operatorname{int}R(F)$ is
contained in a unique full-dimensional cell of the arrangement
$\mathcal H^*$, which we denote by $C(F)$.
\end{claim}
To prove Claim~\ref{cl:cell}, we show that $\sigma^F_j\neq0$ for every
$H_j\in\mathcal H^*$.
Fix $j$ such that $H_j\in\mathcal H^*$, and recall that
\[
H_j=\bigl\{\BFlambda\in\mathbb R^\ell:\ \BFc(\BFlambda)^\top\BFg_j=0\bigr\}
=\Bigl\{\BFlambda\in\mathbb R^\ell:\ \BFc_0^\top\BFg_j+\sum_{i=1}^\ell\lambda_i\,\BFc_i^\top\BFg_j=0\Bigr\}.
\]
Suppose, to the contrary, that
$\sigma^F_j=0$. Then, by~\eqref{eq:zonotope-region},
$\BFc(\BFlambda)^\top\BFg_j=0$ for every $\BFlambda\in\operatorname{int}R(F)$,
that is, $H_j$ is a hyperplane in $\mathbb R^\ell$ that contains the full-dimensional set $\operatorname{int}R(F)$.
This forces $H_j=\mathbb R^\ell\supseteq\BFLambda$, contradicting the
relevance of $H_j$. Therefore $\sigma^F_j\neq0$.

Consequently, by~\eqref{eq:zonotope-region}, for every
$H_j\in\mathcal H^*$ the number $\BFc(\BFlambda)^\top\BFg_j$ has the same
nonzero sign $\sigma^F_j$ for all $\BFlambda\in\operatorname{int}R(F)$.
Hence $\operatorname{int}R(F)$ is contained in a unique full-dimensional cell
of the arrangement $\mathcal H^*$, which proves Claim~\ref{cl:cell}.

\begin{claim}\label{cl:injective}
The map $R(F)\mapsto C(F)$, defined on the critical regions, is
injective.
\end{claim}
Let $R(F)$ and
$R(F')$ be critical regions with $C(F)=C(F')$. Then
$\sigma^F_j=\sigma^{F'}_j$ for every $H_j\in\mathcal H^*$. (If several generators define the same hyperplane of $\mathcal H^*$,
their affine functions are nonzero multiples of each other, so their signs
are determined by the sign of a single representative.) If $H_j$ is not
relevant, then either $\BFLambda\subseteq H_j$, in which case
$\sigma^F_j=\sigma^{F'}_j=0$ by~\eqref{eq:zonotope-region}, or
$H_j\cap\operatorname{int}\BFLambda=\emptyset$, in which case the affine
function $\BFlambda\mapsto\BFc(\BFlambda)^\top\BFg_j$ has a constant nonzero
sign on the convex set $\operatorname{int}\BFLambda$, and again
$\sigma^F_j=\sigma^{F'}_j$. Thus $\BFsigma^F=\BFsigma^{F'}$, so
$N_{\mathcal Z}(F)=N_{\mathcal Z}(F')$, and therefore $F=F'$. This proves
Claim~\ref{cl:injective}.

By Claim~\ref{cl:injective}, the number of critical regions is at most the number of
full-dimensional cells of the arrangement of the $\tau$ hyperplanes in
$\mathcal H^*$, which by Buck's bound~\eqref{eq:buck} with $d=\ell$ is at
most $\sum_{i=0}^{\ell}\binom{\tau}{i}$.

Finally, let $\BFLambda=\mathbb R^\ell$. We show that every
full-dimensional cell $C$ of $\mathcal H^*$ is of the form $C(F)$, so that the
map $R(F)\mapsto C(F)$ is a bijection. By Lemma~\ref{lem:zonotope-fan}, it
suffices to show that $\BFsigma(\BFc(\BFlambda))$ is the same for all
$\BFlambda\in C$. Indeed, fix $\BFlambda_0\in C$ and let $F$ be the set of
optimal solutions at $\BFlambda_0$, so that
$\BFc(\BFlambda_0)\in N_{\mathcal Z}(F)$. Let $\BFlambda\in C$. If
$\BFsigma(\BFc(\BFlambda))=\BFsigma(\BFc(\BFlambda_0))$, then
Lemma~\ref{lem:zonotope-fan} gives $\BFc(\BFlambda)\in N_{\mathcal Z}(F)$,
that is, $F$ is also the set of optimal solutions at $\BFlambda$, and in
particular $\BFlambda\in R(F)$. Hence, once $\BFsigma(\BFc(\BFlambda))$ is
shown to be the same for all $\BFlambda\in C$, we obtain $C\subseteq R(F)$.
We now show that, for each $j$, the sign of $\BFc(\BFlambda)^\top\BFg_j$ does
not depend on $\BFlambda\in C$. If $H_j\in\mathcal H^*$, this holds because $C$ is a
full-dimensional cell of the arrangement $\mathcal H^*$, on which the
function $\BFlambda\mapsto\BFc(\BFlambda)^\top\BFg_j$ defining $H_j$ has a
constant nonzero sign. If $H_j\notin\mathcal H^*$, then, since
$\BFLambda=\mathbb R^\ell$, the set $H_j$ is empty or equal to
$\mathbb R^\ell$, so $\BFc(\BFlambda)^\top\BFg_j=\BFc_0^\top\BFg_j$ does not
depend on $\BFlambda$ at all.
Hence $C\subseteq R(F)$, and therefore
$\operatorname{int}C\subseteq\operatorname{int}R(F)$. Since $C$ is
full-dimensional, $\operatorname{int}C$ is nonempty. Thus $R(F)$ is
full-dimensional and $F$ is the set of optimal solutions at a point of
$\operatorname{int}R(F)$, so $R(F)$ is a critical region by
Definition~\ref{def:critical-region}. Moreover,
$\operatorname{int}C\subseteq\operatorname{int}R(F)\subseteq C(F)$ by
Claim~\ref{cl:cell}, so the
cells $C$ and $C(F)$ intersect, and since distinct cells are disjoint,
$C(F)=C$. If the
hyperplanes in $\mathcal H^*$ are in general position, the number of critical
regions is therefore equal to $\sum_{i=0}^{\ell}\binom{\tau}{i}$.
\end{proof}

We now extend the zonotope bound to an arbitrary polytope $\mathcal P$.
Recall that $D=\{\BFd_1,\ldots,\BFd_t\}$ contains a direction of every edge of
$\mathcal P$, that is, for every edge $[\BFu,\BFv]$ of $\mathcal P$ the vector
$\BFu-\BFv$ is a nonzero multiple of some $\BFd_j$, and write
$\mathcal H^*(D)$ for the set $\mathcal H^*$ of
Theorem~\ref{t:few-edge-directions}, that is, the set of distinct relevant
hyperplanes among $H_{\BFd_1},\ldots,H_{\BFd_t}$, so that
$\tau=|\mathcal H^*(D)|$. If $D$ is the set of generators of a zonotope,
$\mathcal H^*(D)$ is the set $\mathcal H^*$ of Theorem~\ref{thm:zonotope}. Let
$\mathcal Z:=\{\sum_{j=1}^t\mu_j\BFd_j:\ \BFmu\in[0,1]^t\}$ be the zonotope
generated by $D$. The key geometric ingredient is the following result of
Onn and Rothblum~\cite{OnnRothblum2004ConvexCombinatorialOptimization}:
the normal fan of $\mathcal Z$ refines that of $\mathcal P$.

\begin{lemma}\label{lem:fan}
Every normal cone of $\mathcal Z$ is contained in a normal cone of
$\mathcal P$.
\end{lemma}

\begin{proof}[Proof of Theorem~\ref{t:few-edge-directions}]
Let $\mathcal Z$ be the zonotope generated by $D$. Since faces of
$\mathcal P$ and of $\mathcal Z$ both appear, we keep the subscripts
in~\eqref{eq:region-def} and write $R_{\mathcal P}(F)$ and
$R_{\mathcal Z}(G)$. We construct an injective map from the critical
regions of $\mathcal P$ to the critical regions of $\mathcal Z$. Since the
distinct relevant hyperplanes defined by the generators of $\mathcal Z$ are
exactly those in $\mathcal H^*(D)$, Theorem~\ref{thm:zonotope} then shows
that the number of critical regions of $\mathcal P$ is at most
$\sum_{i=0}^{\ell}\binom{\tau}{i}$.

Let $R_{\mathcal P}(F)$ be a critical region of $\mathcal P$ associated to a face $F$ of $\mathcal P$. We first map $R_{\mathcal P}(F)$ to a critical region $R_{\mathcal Z}(G)$ associated to a face $G$ of $\mathcal Z$.
Recall from the observation following Definition~\ref{def:critical-region}
that $\BFc(\BFlambda)\in N_{\mathcal P}(F)$
for every $\BFlambda\in\operatorname{int}R_{\mathcal P}(F)$. Let
$\mathcal G$ be the set of faces $G$ of $\mathcal Z$ with
$N_{\mathcal Z}(G)\subseteq N_{\mathcal P}(F)$, and for each $G\in\mathcal G$
let
\[
U_G:=\bigl\{\BFlambda\in\operatorname{int}\BFLambda:\ \BFc(\BFlambda)\in N_{\mathcal Z}(G)\bigr\},
\]
the set of parameters in $\operatorname{int}\BFLambda$ at which $G$ is the set
of optimal solutions over $\mathcal Z$; it is convex, because
$N_{\mathcal Z}(G)$ is convex and $\BFc(\cdot)$ is affine. Since the normal
cones of $\mathcal Z$ partition $\mathbb R^n$ and, by Lemma~\ref{lem:fan},
each of them lies in a single normal cone of $\mathcal P$, we have
$N_{\mathcal P}(F)=\bigcup_{G\in\mathcal G}N_{\mathcal Z}(G)$. Hence the
full-dimensional set $\operatorname{int}R_{\mathcal P}(F)$, which is contained
in $\operatorname{int}\BFLambda$, is contained in the union of the finitely
many sets $U_G$, $G\in\mathcal G$.
A convex set $U_G$ that is not
full-dimensional lies in a hyperplane of $\mathbb R^\ell$, and finitely many
hyperplanes cannot cover a full-dimensional set. Hence there is
$G\in\mathcal G$ with $U_G$ full-dimensional.

Then $R_{\mathcal Z}(G)$ is a critical region. Indeed,
$U_G\subseteq R_{\mathcal Z}(G)$, so $R_{\mathcal Z}(G)$ is
full-dimensional, and $G$ is the set of optimal solutions at every point of
the nonempty set
$\operatorname{int}U_G\subseteq\operatorname{int}R_{\mathcal Z}(G)$. Hence
$R_{\mathcal Z}(G)$ is a critical region by
Definition~\ref{def:critical-region}.

The map $R_{\mathcal P}(F)\mapsto R_{\mathcal Z}(G)$ is injective.
Indeed, a critical region determines its face, so if $R_{\mathcal P}(F)$ and
$R_{\mathcal P}(F')$ are mapped to the same critical region
$R_{\mathcal Z}(G)$, then the nonempty cone $N_{\mathcal Z}(G)$ is contained
in both $N_{\mathcal P}(F)$ and $N_{\mathcal P}(F')$. Since the normal cones
of $\mathcal P$ are pairwise disjoint, $F=F'$.

Finally, we show that the bound is attained. Let $n:=\ell+1$,
$\BFc_i:=\BFe_{i+1}$ for $i=0,\ldots,\ell$, and $\BFLambda:=\mathbb R^\ell$, so
that $\ell^*=\ell$. Let $\mathcal P$ be the zonotope generated by vectors
$\BFg_1,\ldots,\BFg_\tau\in\mathbb R^{\ell+1}$ chosen so that the hyperplanes
\[
H_{\BFg_j}=\Bigl\{\BFlambda\in\mathbb R^\ell:\ g_{j,1}+\sum_{i=1}^{\ell}\lambda_i\,g_{j,i+1}=0\Bigr\},
\qquad j=1,\ldots,\tau,
\]
are distinct and in general position; this holds for a generic choice of
$\BFg_1,\ldots,\BFg_\tau$. With $D:=\{\BFg_1,\ldots,\BFg_\tau\}$, all these
hyperplanes are relevant, so the bound is $\sum_{i=0}^{\ell}\binom{\tau}{i}$,
and Theorem~\ref{thm:zonotope} shows that it is attained.
\end{proof}

We next derive consequences of Theorem~\ref{t:few-edge-directions} for
structured polytopes.

Following Hrube{\v s} and Yehudayoff~\cite{HrubesYehudayoff2021}, we call
two vectors $\BFw,\BFw'\in\mathbb R^E$ \emph{order-equivalent} if, for all
$a,b\in E$, $w_a\le w_b$ if and only if $w'_a\le w'_b$, and we call a
polytope $\mathcal P\subseteq\mathbb R^E$ \emph{greedy-like} if
order-equivalent objective vectors have the same set of optimal solutions
over $\mathcal P$. Matroid base polytopes are greedy-like, by the greedy
algorithm, and so are permutahedra~\cite{HrubesYehudayoff2021}.

\begin{corollary}\label{cor:special-polytopes}
If $\mathcal P\subseteq\mathbb R^E$ is a greedy-like polytope, for
instance a matroid base polytope, or a polymatroid on a finite set $E$, then,
for fixed $\ell$, the number of critical regions is $O(|E|^{2\ell})$.
\end{corollary}

\begin{proof}
We first show that every edge $[\BFu,\BFv]$ of a greedy-like polytope
$\mathcal P$ is parallel to some $\BFe_a-\BFe_b$. The order-equivalence
classes are convex cones that partition $\mathbb R^E$; a class on which the
coordinates take $k$ distinct values has dimension $k$. Since $\mathcal P$ is
greedy-like, each class lies in a single normal cone of $\mathcal P$, so the
normal cone $N_{\mathcal P}([\BFu,\BFv])$, which has dimension $|E|-1$, is the
union of finitely many classes. As in the proof of
Theorem~\ref{t:few-edge-directions}, one of them, say $C$, has dimension
$|E|-1$. Then there are $a\neq b$ such that $w_a=w_b$ for all $\BFw\in C$,
and $C$ spans the hyperplane $\{\BFw:\ w_a=w_b\}$. Since $\BFu$ and $\BFv$ are
both optimal for every $\BFw\in C$, we have $\BFw^\top(\BFu-\BFv)=0$ on $C$,
hence on this hyperplane, and $\BFu-\BFv$ is a multiple of $\BFe_a-\BFe_b$.

Every edge of a polymatroid is parallel to some $\BFe_e$ or
$\BFe_a-\BFe_b$~\cite{Topkis1984AdjacencyPolymatroids}. Hence
$D=\{\BFe_a-\BFe_b:\ a,b\in E,\ a<b\}\cup\{\BFe_e:\ e\in E\}$ contains a
direction of every edge of $\mathcal P$ in both cases, and
$\tau\le|D|=\binom{|E|}{2}+|E|$. By Theorem~\ref{t:few-edge-directions}, the
number of critical regions is at most
$\sum_{i=0}^{\ell}\binom{\tau}{i}=O(|E|^{2\ell})$.
\end{proof}

We compare these bounds with known results. For $\ell=1$, the bound for the
cube $[0,1]^n$ gives at most $n$ breakpoints and, since the proof of
Corollary~\ref{cor:special-polytopes} gives $\tau\le\binom{|E|}{2}$ for a
greedy-like polytope, the bound for such a polytope gives at most
$\binom{|E|}{2}$ breakpoints; this recovers the corresponding bounds of
Hrube\v{s} and Yehudayoff~\cite{HrubesYehudayoff2021}.
For a matroid with ground set $E$ and rank $r$, the bound $\binom{|E|}{2}$ is
weaker than Gusfield's single-parameter bound
$|E|\min\{\sqrt r,\sqrt{|E|-r}\}$~\cite{gusfield1980}, which was improved to
$O(|E|\min\{r,|E|-r\}^{1/3})$ by Dey~\cite{Dey1998PlanarKSets} via a reduction
of Eppstein~\cite{Eppstein1998GeometricLowerBoundsParametricMatroid}; by
Eppstein's lower bound, this is tight for $\BFLambda=\mathbb R$.
 For several parameters, the bound $O(|E|^{2\ell})$ of
Corollary~\ref{cor:special-polytopes} holds for every convex domain
$\BFLambda$ and recovers the known bounds of the same order: for
matroids and box domains, the bound of Hausbrandt and
Ruzika~\cite{HausbrandtRuzika2025}, and, for spanning trees,
the bound $2|E|^{2\ell}$ on the number of extreme supported points with
$\ell+1$ objectives~\cite{CorreiaPaqueteFigueira2021},
attributed to Seipp~\cite{Seipp2013AdjacencyCardinality}.

Counting only the relevant hyperplanes can improve the order of these
bounds when the parameter domain is small. Consider, for instance, local
sensitivity analysis of a matroid with ground set $E=\{1,\ldots,n\}$ and
rank $r$ with a single parameter: let $\ell=1$, $\BFc_0=(1,2,\ldots,n)$,
$\BFc_1=(\gamma_1,\ldots,\gamma_n)\in[-1,1]^n$ and $\BFLambda=[-1,1]$. For
$\lambda\in\BFLambda$, the weight $i+\lambda\gamma_i$ of element $i$ lies in
$[i-1,i+1]$, so the weights of elements $i$ and $j$ can coincide at an
interior point of $\BFLambda$ only if $|i-j|=1$ (since
$|\lambda(\gamma_i-\gamma_j)|<2$ for $|\lambda|<1$). Hence $\tau\le n-1$, and
Theorem~\ref{t:few-edge-directions} gives at most $n$ critical regions,
whereas Dey's bound, which does not depend on the parameter domain, gives
$O(n\min\{r,n-r\}^{1/3})$. The bound $n$ is tight up to a factor of $2$: for even $n$ and suitable
$\gamma_1,\ldots,\gamma_n$, the partition matroid whose blocks are the pairs
$\{2k-1,2k\}$ has $n/2+1$ critical regions.

For a general polytope defined by $m$ halfspaces in $\mathbb R^n$, the number of
edge directions  is at most $\binom{m}{n-1}$, and
Theorem~\ref{t:few-edge-directions} gives a weak bound. The bound remains
polynomial, however, for a zonotope intersected with a few halfspaces.

\begin{corollary}\label{cor:zonotope-plus-halfspaces}
Let $\mathcal Z\subseteq\mathbb R^n$ be a zonotope generated by
$\BFg_1,\ldots,\BFg_t$, and let
$\mathcal P:=\mathcal Z\cap\{\BFx\in\mathbb R^n:\ \BFa_i^\top\BFx\le b_i,\
i=1,\ldots,s\}$. Then the number of critical regions is at most
$\sum_{i=0}^{\ell}\binom{N}{i}$ with $N:=\binom{s+t}{s+1}\le t^{s+1}$,
which is $O(t^{(s+1)\ell})$ for fixed $\ell$ and $s$.
\end{corollary}

\begin{proof}
Write $\mathcal Z=\BFx_0+\BFG[0,1]^t$ with
$\BFG=[\BFg_1\ \cdots\ \BFg_t]$. Then $\mathcal P=\BFx_0+\BFG\mathcal Q$, where
\[
\mathcal Q:=[0,1]^t\cap\bigl\{\BFu\in\mathbb R^t:\
(\BFG^\top\BFa_i)^\top\BFu\le b_i-\BFa_i^\top\BFx_0,\ i=1,\ldots,s\bigr\}.
\]
Every edge direction of an affine image of a polytope is the image of an edge
direction of the
polytope~\cite{OnnRothblum2004ConvexCombinatorialOptimization}.
Hence, if $D'$ contains a direction of every edge of $\mathcal Q$, then
$D:=\{\BFG\BFd:\ \BFd\in D',\ \BFG\BFd\neq\BFzero\}$ contains a direction of
every edge of $\mathcal P$, and $|D|\le|D'|$.

We bound $\tau$, the number of distinct relevant hyperplanes defined by
the edge directions of $\mathcal P$. Since $\tau\le|D|\le|D'|$, it suffices
to bound the number of edge directions of $\mathcal Q$. An edge of
$\mathcal Q$ is determined by $t-1$ linearly independent active constraints.
If $j\le s$ of them are among the $s$ additional inequalities, the remaining
$t-1-j$ are box constraints $u_p=0$ or $u_p=1$, and the direction of the edge
depends only on which coordinates $p$ they fix. Hence, by Vandermonde's
identity, $\mathcal Q$ has at most
\[
\sum_{j=0}^{s}\binom{s}{j}\binom{t}{t-1-j}
=\binom{s+t}{s+1}
=\prod_{p=0}^{s}\frac{t+p}{p+1}
\le t^{s+1}
\]
edge directions, where we used $t+p\le t(p+1)$. Thus $\tau\le N\le t^{s+1}$,
and the claim follows from Theorem~\ref{t:few-edge-directions}.
\end{proof}

For example, the linear relaxation of the knapsack problem,
$\mathcal P=[0,1]^n\cap\{\BFx\in\mathbb R^n:\ \BFa^\top\BFx\le b\}$, is a
cube intersected with one halfspace, so Corollary~\ref{cor:zonotope-plus-halfspaces}
with $t=n$ and $s=1$ gives $O(n^{2\ell})$ critical regions for fixed $\ell$.

\section{Lattice polytopes}\label{sec:lattice-polytope}

In this section, $\mathcal P\subseteq[0,K]^n$ is a lattice polytope for some
$K\in\mathbb Z_{\ge0}$, the vectors $\BFc_0,\BFc_1,\ldots,\BFc_\ell$ are
integral, and $\BFLambda\subseteq\mathbb R^\ell$ is a nonempty convex set,
not necessarily full-dimensional.
Carstensen~\cite{Carstensen1983MP} studied linear optimization over finite sets
$S\subseteq\{0,1\}^n$ with one parameter. Since $\operatorname{conv}(S)$ is a lattice polytope whose
vertices lie in $S$, these problems are covered by our setting with
$\mathcal P=\operatorname{conv}(S)$ and $K=1$. She showed that the number of
breakpoints is at most
$\min\{(2\|\BFc_1\|_\infty+1)n,\ (4\|\BFc_0\|_\infty+2)n\}$. In her
thesis~\cite{Carstensen1983}, she extended the
argument to two parameters and showed that the number of critical regions is at
most
\[
\min\bigl\{(2n\|\BFc_1\|_\infty+1)(2n\|\BFc_2\|_\infty+1),\
2(2n\|\BFc_0\|_\infty+1)(2n\|\BFc_j\|_\infty+1)\ (j=1,2)\bigr\}.
\]

We proceed in two steps. First, we extend her bounds to any number
of parameters and to lattice polytopes in $[0,K]^n$ (Theorem~\ref{thm:lattice-polytope-norm-bound}).
The resulting bound depends on the vectors used to describe the objective
family, whereas the critical regions depend only on the objective vectors
$\BFc(\BFlambda)$, $\BFlambda\in\BFLambda$. We therefore state it for any
integral vectors whose affine span contains these objective vectors. Second, we choose these vectors as short as possible in the
lattice $\mathcal L$, which gives a bound in terms of its successive minima
(Theorem~\ref{thm:lattice-successive-minima}) and proves
Theorem~\ref{t:lattice-bound}.

\begin{theorem}\label{thm:lattice-polytope-norm-bound}
Let $\mathcal P\subseteq[0,K]^n$ be a lattice polytope, let
$\BFc_0,\ldots,\BFc_\ell\in\mathbb Z^n$, and let
$\hat{\BFc}_0,\hat{\BFc}_1,\ldots,\hat{\BFc}_k\in\mathbb Z^n$, $k\ge1$, be such
that $\BFc(\BFLambda)
\subseteq\hat{\BFc}_0+\operatorname{span}\{\hat{\BFc}_1,\ldots,\hat{\BFc}_k\}$.
Let $q_i:=K\|\hat{\BFc}_i\|_1+1$ for $i=0,\ldots,k$. Then the number of
critical regions is at most
\[
\min\Bigl\{\prod_{i=1}^{k}q_i,\ \ 2\min_{1\le j\le k}\ \prod_{\substack{0\le i\le k\\ i\neq j}}q_i\Bigr\}.
\]
\end{theorem}

With $\hat{\BFc}_i=\BFc_i$ and $k=\ell$, the first bound is
$\prod_{i=1}^{\ell}(K\|\BFc_i\|_1+1)$, which extends Carstensen's bounds to
any number of parameters.

\begin{proof}
Let $\hat{\BFC}:=[\hat{\BFc}_1\ \cdots\ \hat{\BFc}_k]$. By assumption,
$\BFc(\BFlambda)-\hat{\BFc}_0$ lies in the column space of $\hat{\BFC}$ for
every $\BFlambda\in\BFLambda$, hence for every
$\BFlambda\in\operatorname{aff}\BFLambda$. Let
$\BFmu(\BFlambda):=\hat{\BFC}^+(\BFc(\BFlambda)-\hat{\BFc}_0)$, where
$\hat{\BFC}^+$ is the pseudoinverse of $\hat{\BFC}$. Then
$\BFmu:\mathbb R^\ell\to\mathbb R^k$ is affine and
$\BFc(\BFlambda)=\hat{\BFc}_0+\hat{\BFC}\BFmu(\BFlambda)$ for every
$\BFlambda\in\operatorname{aff}\BFLambda$. For a vertex $\BFv$ of
$\mathcal P$ and $i=0,\ldots,k$, let $a_i(\BFv):=\hat{\BFc}_i^\top\BFv$, so that
\[
\BFc(\BFlambda)^\top\BFv=a_0(\BFv)+\sum_{i=1}^{k}\mu_i(\BFlambda)\,a_i(\BFv),
\qquad\BFlambda\in\operatorname{aff}\BFLambda.
\]
Write $\hat{\BFc}_i=\hat{\BFc}_i^+-\hat{\BFc}_i^-$ with
$\hat{\BFc}_i^+,\hat{\BFc}_i^-\ge\BFzero$ the componentwise positive and
negative parts. Since $\BFzero\le\BFv\le K\mathbf 1$ and $\BFv$ is integral,
$a_i(\BFv)$ is an integer in
$[-K\|\hat{\BFc}_i^-\|_1,\,K\|\hat{\BFc}_i^+\|_1]$, so it takes at most
$K\|\hat{\BFc}_i\|_1+1=q_i$ values.

For each critical region $R(F)$, fix a vertex $\BFv_F$ of $F$ and let
$L_F(\BFlambda):=\BFc(\BFlambda)^\top\BFv_F$. Since $\BFv_F$ is optimal at
every $\BFlambda\in R(F)$, for any two critical regions $R(F)$ and $R(F')$ we
have
\begin{equation}\label{eq:lattice-domination}
L_F(\BFlambda)\ge L_{F'}(\BFlambda)\qquad\text{for all }\BFlambda\in R(F).
\end{equation}
Moreover, if $L_F$ and $L_{F'}$ coincide on $\BFLambda$, then $F=F'$. Indeed,
take $\BFlambda\in\operatorname{ri}R(F)$. By
Proposition~\ref{pro:face-tie-equality}, every point of $F'$ has the value
$L_{F'}(\BFlambda)=L_F(\BFlambda)$, which is the optimal value. By the
observation following Definition~\ref{def:critical-region}, $F$ is the set of
optimal solutions at $\BFlambda$, so $F'\subseteq F$; by symmetry, $F=F'$.

\emph{First bound.} Let $R(F)$ and $R(F')$ be critical regions such
that $a_i(\BFv_F)=a_i(\BFv_{F'})$ for $i=1,\ldots,k$. Then $L_F-L_{F'}$ is the
constant $a_0(\BFv_F)-a_0(\BFv_{F'})$, which is nonnegative
by~\eqref{eq:lattice-domination} and, exchanging the roles of $F$ and $F'$,
nonpositive. Hence $L_F=L_{F'}$, and $F=F'$. Thus the map
$R(F)\mapsto(a_1(\BFv_F),\ldots,a_k(\BFv_F))$ is injective, and the number of
critical regions is at most $\prod_{i=1}^{k}q_i$.

\emph{Second bound.} Fix $j\in\{1,\ldots,k\}$, and group the critical
regions $R(F)$ according to the values $a_i(\BFv_F)$, $i\neq j$; there are at
most $\prod_{i\neq j}q_i$ groups. Within a group,
$L_F-L_{F'}=d\,\mu_j$ with $d:=a_j(\BFv_F)-a_j(\BFv_{F'})$, and $d\neq0$ if
$F\neq F'$. Suppose that a group contains three critical regions, with
values $b_1<b_2<b_3$ of $a_j$, and let $R(F)$ be the region with value $b_2$.
By~\eqref{eq:lattice-domination}, comparing $R(F)$ with the region of value
$b_1$ gives $\mu_j\ge0$ on $\operatorname{ri}R(F)$, and comparing it with the
region of value $b_3$ gives $\mu_j\le0$. Hence the affine function $\mu_j$
vanishes on $\operatorname{ri}R(F)$, and therefore on
$\operatorname{aff}R(F)=\operatorname{aff}\BFLambda$. Then the functions
$L_{F'}$ of all regions in the group coincide on $\BFLambda$, which contradicts
the fact that the three regions are distinct. Hence each group contains at
most two critical regions.
\end{proof}

The same argument shows that the factor $2$ in the second bound
can be replaced by $1$ if $\mu_j$ does not take both signs on
$\operatorname{ri}\BFLambda$. For $\hat{\BFc}_i=\BFc_i$, $i=0,\ldots,\ell$,
with $\BFc_1,\ldots,\BFc_\ell$ linearly independent, we have
$\BFmu(\BFlambda)=\BFlambda$, and this means that the hyperplane
$\{\BFlambda:\lambda_j=0\}$ is not relevant to $\BFLambda$ in the sense of
Definition~\ref{def:relevant-hyperplane}.

We now choose the vectors $\hat{\BFc}_i$ in
Theorem~\ref{thm:lattice-polytope-norm-bound} as short as possible. As in the
Introduction, we assume that $\BFc_1,\ldots,\BFc_\ell$ are linearly
independent; since Theorem~\ref{thm:lattice-polytope-norm-bound} does not use
this assumption, the general case follows by replacing $\ell$ with
$\dim\operatorname{span}\{\BFc_1,\ldots,\BFc_\ell\}$. The set
$\mathcal L=\operatorname{span}\{\BFc_1,\ldots,\BFc_\ell\}\cap\mathbb Z^n$ is a
subgroup of $\mathbb Z^n$, hence discrete; it lies in an $\ell$-dimensional
space and contains the $\ell$ linearly independent vectors
$\BFc_1,\ldots,\BFc_\ell$, so it is a lattice of rank $\ell$. Its successive minima with respect to the
$\ell_1$-norm are
\[
\lambda_i(\mathcal L):=\inf\bigl\{r>0:\ \mathcal L\cap B_1(\BFzero,r)\text{ contains }i\text{ linearly independent vectors}\bigr\},
\qquad i=1,\ldots,\ell,
\]
where $B_1(\BFzero,r)$ is the open $\ell_1$-ball of radius $r$. Since
$\mathcal L$ is discrete, $\mathcal L$ contains $i$ linearly independent
vectors of $\ell_1$-norm at most $\lambda_i(\mathcal L)$. For the offset, let
\[
\delta_0:=\min\bigl\{\|\hat{\BFc}_0\|_1:\ \hat{\BFc}_0\in\BFc_0+\mathcal L\bigr\},
\]
the minimum being attained for the same reason.

Short vectors attaining the successive minima can be chosen greedily:
let $\hat{\BFc}_1$ be a shortest nonzero vector of $\mathcal L$ and, for
$i=2,\ldots,\ell$, let $\hat{\BFc}_i$ be a shortest vector of
$\mathcal L\setminus\operatorname{span}\{\hat{\BFc}_1,\ldots,\hat{\BFc}_{i-1}\}$,
all norms being $\ell_1$-norms. These vectors exist because $\mathcal L$ is
discrete, and they are linearly independent by construction.

\begin{lemma}\label{lem:greedy-successive-minima}
The greedy vectors satisfy $\|\hat{\BFc}_i\|_1=\lambda_i(\mathcal L)$ for
$i=1,\ldots,\ell$.
\end{lemma}

\begin{proof}
Fix $i$. The vectors $\hat{\BFc}_1,\ldots,\hat{\BFc}_i$ are linearly
independent, and $\|\hat{\BFc}_1\|_1\le\cdots\le\|\hat{\BFc}_i\|_1$, because
$\hat{\BFc}_{p+1}$ was a candidate at stage $p$. Hence
$\lambda_i(\mathcal L)\le\|\hat{\BFc}_i\|_1$. Conversely, $\mathcal L$ contains
$i$ linearly independent vectors of norm at most $\lambda_i(\mathcal L)$, and
at least one of them lies outside the $(i-1)$-dimensional space
$\operatorname{span}\{\hat{\BFc}_1,\ldots,\hat{\BFc}_{i-1}\}$. By the choice of
$\hat{\BFc}_i$, we get $\|\hat{\BFc}_i\|_1\le\lambda_i(\mathcal L)$.
\end{proof}

\begin{theorem}\label{thm:lattice-successive-minima}
Let $\mathcal P\subseteq[0,K]^n$ be a lattice polytope and let
$\BFc_0,\ldots,\BFc_\ell\in\mathbb Z^n$ with $\BFc_1,\ldots,\BFc_\ell$ linearly
independent. Then the number of critical regions is at most
\[
\min\Bigl\{\prod_{i=1}^{\ell}\bigl(K\lambda_i(\mathcal L)+1\bigr),\ \
2\bigl(K\delta_0+1\bigr)\prod_{i=1}^{\ell-1}\bigl(K\lambda_i(\mathcal L)+1\bigr)\Bigr\}.
\]
In particular, Theorem~\ref{t:lattice-bound} holds, by the reduction to
linearly independent $\BFc_1,\ldots,\BFc_\ell$ described above.
\end{theorem}

\begin{proof}
Let $\hat{\BFc}_1,\ldots,\hat{\BFc}_\ell$ be the greedy vectors, and let
$\hat{\BFc}_0\in\BFc_0+\mathcal L$ with $\|\hat{\BFc}_0\|_1=\delta_0$. The
vectors $\hat{\BFc}_1,\ldots,\hat{\BFc}_\ell$ are $\ell$ linearly independent
vectors in the $\ell$-dimensional space
$\operatorname{span}\{\BFc_1,\ldots,\BFc_\ell\}$, so they span it, and
$\hat{\BFc}_0-\BFc_0\in\mathcal L$ lies in it. Hence
$\BFc(\BFLambda)\subseteq\hat{\BFc}_0+\operatorname{span}\{\hat{\BFc}_1,\ldots,\hat{\BFc}_\ell\}$,
and Theorem~\ref{thm:lattice-polytope-norm-bound} applies with $k=\ell$. By
Lemma~\ref{lem:greedy-successive-minima}, $q_i=K\lambda_i(\mathcal L)+1$ for
$i\ge1$, and $q_0=K\delta_0+1$. The first bound of Theorem~\ref{thm:lattice-polytope-norm-bound} and its
second bound with $j=\ell$ give the claim; this choice of $j=\ell$
minimizes the second bound, since $\lambda_\ell(\mathcal L)$ is the largest
of the successive minima.
\end{proof}

For $\ell=1$, the second bound is
$2(K\delta_0+1)\le2(K\|\BFc_0\|_1+1)$, and the right-hand side does not depend
on $\BFc_1$.

\begin{proposition}\label{pro:compute-successive-minima}
For fixed $\ell$, the greedy vectors $\hat{\BFc}_1,\ldots,\hat{\BFc}_\ell$
and a vector $\hat{\BFc}_0$ attaining $\delta_0$ can be computed in
polynomial time.
\end{proposition}

\begin{proof}
A lattice basis $\BFv_1,\ldots,\BFv_\ell$ of $\mathcal L$ can be computed
in polynomial time from a Smith normal form of
$[\BFc_1\ \cdots\ \BFc_\ell]$~\cite{Storjohann2013}: if
$\BFU[\BFc_1\ \cdots\ \BFc_\ell]\BFV$ is in Smith normal form with $\BFU$ and
$\BFV$ unimodular, then $\BFv_j:=\BFU^{-1}\BFe_j$, $j=1,\ldots,\ell$. Every
vector of $\mathcal L$ is then $\sum_{j=1}^\ell m_j\BFv_j$ with
$\BFm\in\mathbb Z^\ell$.

Consider stage $i$ of the greedy construction, and let
$\BFu_1,\ldots,\BFu_{n-i+1}$ be integral vectors spanning the orthogonal
complement of $\operatorname{span}\{\hat{\BFc}_1,\ldots,\hat{\BFc}_{i-1}\}$ (for $i=1$, the unit vectors; for $i\ge2$, a rational basis of the null
space of the matrix with rows $\hat{\BFc}_1^\top,\ldots,\hat{\BFc}_{i-1}^\top$,
computed by Gaussian elimination and multiplied by a common denominator, which
takes polynomial time). A vector $\BFx$ lies outside this span if and only
if $\BFu_t^\top\BFx\neq0$ for some $t$. Since $\mathcal L=-\mathcal L$ and
$\BFu_t^\top\BFx$ is an integer for $\BFx\in\mathcal L$, a shortest vector of
$\mathcal L$ outside the span is an optimal solution of a feasible problem with
the smallest optimal value among
\[
\min\Bigl\{\|\BFx\|_1:\ \BFx=\sum_{j=1}^{\ell}m_j\BFv_j,\ \BFm\in\mathbb Z^\ell,\
\BFu_t^\top\BFx\ge1\Bigr\},\qquad t=1,\ldots,n-i+1.
\]
Similarly, $\delta_0=\min\{\|\BFc_0+\sum_{j=1}^{\ell}m_j\BFv_j\|_1:\
\BFm\in\mathbb Z^\ell\}$. After writing the $\ell_1$-norm with $n$ auxiliary
continuous variables, each of these problems is a mixed-integer linear program
with $\ell$ integer variables, which can be solved in polynomial time for
fixed $\ell$ by Lenstra's algorithm~\cite{Lenstra1983FixedVariables}.
\end{proof}

We compare these bounds with Carstensen's. Since
$\BFc_1,\ldots,\BFc_\ell$ are linearly independent vectors of $\mathcal L$,
$\lambda_i(\mathcal L)$ is at most the $i$-th smallest of the norms
$\|\BFc_1\|_1,\ldots,\|\BFc_\ell\|_1$, and $\delta_0\le\|\BFc_0\|_1$. Hence
\[
\prod_{i=1}^{\ell}\bigl(K\lambda_i(\mathcal L)+1\bigr)
\le\prod_{i=1}^{\ell}\bigl(K\|\BFc_i\|_1+1\bigr)
\le\prod_{i=1}^{\ell}\bigl(Kn\|\BFc_i\|_\infty+1\bigr),
\]
which is smaller than the natural extension
$\prod_{i=1}^{\ell}(2Kn\|\BFc_i\|_\infty+1)$ of her first bound by a factor of
at least $(3/2)^\ell$, approaching $2^\ell$ when the entries are large; the same holds for her second bound if
$\BFc_0\neq\BFzero$; if $\BFc_0=\BFzero$, the factors corresponding to
$\BFc_0$ equal $1$ in both bounds, and the gain is at least
$(3/2)^{\ell-1}$. The gain can be much larger. For instance,
let $\BFc_0=\nu\BFe_1$, $\BFc_1=\nu\BFe_1+\BFe_2$ and
$\BFc_2=(\nu+1)\BFe_1+\BFe_2$ for a large integer $\nu$. Then
$\mathcal L=\mathbb Z\BFe_1+\mathbb Z\BFe_2$, so
$\lambda_1(\mathcal L)=\lambda_2(\mathcal L)=1$ and $\delta_0=0$, and
Theorem~\ref{thm:lattice-successive-minima} gives at most $2(K+1)$ critical
regions, whereas all of Carstensen's bounds grow with $\nu$.

Theorem~\ref{thm:lattice-successive-minima} is not always sharp. Assume
that $\BFLambda$ is full-dimensional, and let
$\hat{\BFc}_0,\hat{\BFc}_1,\ldots,\hat{\BFc}_\ell$ be as in the proof of
Theorem~\ref{thm:lattice-successive-minima}. The set
$\pi(\mathcal P):=\{(\hat{\BFc}_0^\top\BFx,\hat{\BFc}_1^\top\BFx,\ldots,\hat{\BFc}_\ell^\top\BFx):\ \BFx\in\mathcal P\}$
is a lattice polytope in $\mathbb R^{\ell+1}$. It is contained in a box whose
sides contain $q_0=K\delta_0+1$ and $q_i=K\lambda_i(\mathcal L)+1$ integers,
$i=1,\ldots,\ell$. By Proposition~\ref{pro:face-tie-equality}, as in the proof
of Theorem~\ref{thm:lattice-polytope-norm-bound}, distinct critical regions
correspond to distinct vertices of $\pi(\mathcal P)$. If $\pi(\mathcal P)$ is
full-dimensional, a theorem of Andrews~\cite{Andrews1963} (see
also~\cite{Barany2008RandomPoints}) therefore bounds the number of critical
regions by $O\bigl((q_0q_1\cdots q_\ell)^{\ell/(\ell+2)}\bigr)$ for fixed
$\ell$. This is smaller than the bound of
Theorem~\ref{thm:lattice-successive-minima} when $q_0,\ldots,q_\ell$ are of
the same order. Its exponent cannot be improved, as the convex hull of the
integer points in a ball shows~\cite{BaranyLarman1998}. When $q_0$ is much
larger than $(q_1\cdots q_\ell)^{2/\ell}$, the bound of
Theorem~\ref{thm:lattice-successive-minima} is smaller.

\section{Offline--online query algorithms}
\label{sec:offline-online}
The structures underlying Theorems~\ref{t:few-edge-directions}
and~\ref{t:lattice-bound} can be preprocessed so that, for a given parameter
value, an optimal solution is returned without solving a linear optimization
problem over $\mathcal P$. Throughout this section, the parameter dimension
$\ell$ is fixed.

\subsection{Polytopes with few edge directions}
\label{subsec:hierarchical-cutting}

Let $D=\{\BFd_1,\ldots,\BFd_t\}$ contain a direction of every edge of
$\mathcal P$. We assume that $\BFLambda$ is given by a strong
optimization oracle, which returns the exact supremum and infimum of a linear
function over $\BFLambda$ and, for a given simplex $\Delta$, a point of
$\operatorname{int}\Delta\cap\operatorname{ri}\BFLambda$ if this set is
nonempty; we also assume that $\operatorname{aff}\BFLambda$ is known. If
$\BFLambda$ is a polyhedron given by linear inequalities, all of these are
linear programs in $\ell$ variables, which can be solved in linear time for
fixed $\ell$~\cite{chazelle1996linear}. The set $H_{\BFd_j}$ is
relevant if and only if the affine function
$\BFlambda\mapsto\BFc(\BFlambda)^\top\BFd_j$ takes both a negative and a
positive value on $\BFLambda$. Indeed, an affine function that takes both
signs on $\BFLambda$ also does so on $\operatorname{ri}\BFLambda$, so it
vanishes at a point of $\operatorname{ri}\BFLambda$ but not on all of
$\BFLambda$; conversely, if it vanishes at a point of
$\operatorname{ri}\BFLambda$ and not on all of $\BFLambda$, it takes both
signs near that point. Hence the set $\mathcal H^*(D)$ of distinct relevant
hyperplanes, with $\tau=|\mathcal H^*(D)|$, is found
with two oracle calls for each $j$. By
Lemma~\ref{lem:parameter-space-reductions}, since
$\operatorname{aff}\BFLambda$ is known, we may then assume that
$\BFLambda$ is full-dimensional; the map $\rho$ of the lemma is affine, so it
can be applied to a query in constant time.

\begin{proposition}\label{pro:query-edge-directions}
Let $\BFLambda$ be full-dimensional and $\ell\ge2$. After a preprocessing that takes
$O(\tau^\ell)$ time and $O(n\tau^\ell)$ space and solves $O(\tau^\ell)$ convex feasibility
problems over $\BFLambda$ and $O(\tau^\ell)$ linear optimization problems
over $\mathcal P$, an optimal vertex of $\mathcal P$ can be returned for every
$\BFlambda\in\BFLambda$ in $O(\log\tau)$ time. For $\ell=1$, the same
holds with $O(\tau\log\tau)$ preprocessing time and $O(n\tau)$ space.
\end{proposition}

\begin{proof}
Let $C$ be a full-dimensional cell of the arrangement of
$\mathcal H^*(D)$. We first show that the set of optimal solutions is the same
face $F_C$ of $\mathcal P$ for all
$\BFlambda\in C\cap\operatorname{int}\BFLambda$. Let $j\in\{1,\ldots,t\}$.
If $H_{\BFd_j}$ is relevant, then $H_{\BFd_j}\in\mathcal H^*(D)$ does not meet
$C$. Otherwise, either $\BFLambda\subseteq H_{\BFd_j}$, or $H_{\BFd_j}$ does
not meet $\operatorname{int}\BFLambda$. In each case, the affine function
$\BFlambda\mapsto\BFc(\BFlambda)^\top\BFd_j$ either vanishes on the convex set
$C\cap\operatorname{int}\BFLambda$ or has no zero on it, so its sign is
constant there. By Lemma~\ref{lem:zonotope-fan}, applied to the zonotope
$\mathcal Z$ generated by $D$, all vectors $\BFc(\BFlambda)$ with
$\BFlambda\in C\cap\operatorname{int}\BFLambda$ lie in the same normal cone
of $\mathcal Z$, and by Lemma~\ref{lem:fan} they lie in the same normal cone
$N_{\mathcal P}(F_C)$.

We build the point-location structure of
Chazelle~\cite{chazelle1993cutting} for the arrangement of
$\mathcal H^*(D)$, which takes $O(\tau^\ell)$ time and space. It is a tree of
depth $O(\log\tau)$ whose nodes are (possibly unbounded) simplices,
each with a constant number of children; its $O(\tau^\ell)$ leaves are
the simplices of the last cutting, each of which is contained in a
single cell of the arrangement~\cite{chazelle1993cutting}, so
the interior of each leaf $\Delta$ is contained in a full-dimensional cell
$C_\Delta$. For each leaf $\Delta$, we
find a point $\BFlambda_\Delta\in\operatorname{int}\Delta\cap\operatorname{int}\BFLambda$
or decide that none exists. If $\BFlambda_\Delta$ exists, we store an optimal
vertex $\BFv_\Delta$ of
$\max\{\BFc(\BFlambda_\Delta)^\top\BFx:\ \BFx\in\mathcal P\}$; the
stored vertices take $O(n\tau^\ell)$ space. Since
$\BFv_\Delta\in F_{C_\Delta}$, the vertex $\BFv_\Delta$ is optimal for every
$\BFlambda\in\operatorname{int}\Delta\cap\operatorname{int}\BFLambda$, and,
by continuity, for every $\BFlambda$ in the closure of this set.

Given $\BFlambda\in\operatorname{int}\BFLambda$, we
descend the tree, choosing at each node a child that contains $\BFlambda$,
until we reach a leaf $\Delta$; this takes $O(\log\tau)$ time. We return
$\BFv_\Delta$. Since $\BFlambda$ lies in the closure of
$\operatorname{int}\Delta$ and $\operatorname{int}\BFLambda$ is a
neighborhood of $\BFlambda$, every neighborhood of $\BFlambda$ meets
$\operatorname{int}\Delta\cap\operatorname{int}\BFLambda$. Hence
$\BFv_\Delta$ was stored, and it is optimal at $\BFlambda$ by continuity.

A point $\BFlambda_0$ on the boundary of $\BFLambda$ is handled by
symbolic perturbation: we fix one of the points
$\bar{\BFlambda}:=\BFlambda_\Delta\in\operatorname{int}\BFLambda$ computed in
the preprocessing and descend the tree with
$(1-\epsilon)\BFlambda_0+\epsilon\bar{\BFlambda}$, where $\epsilon>0$ is a
symbol, so that each affine test is decided by its value at $\BFlambda_0$
and, if this value is zero, by its value at $\bar{\BFlambda}$. The perturbed
point lies in $\operatorname{int}\BFLambda$, so the returned vertex is optimal
there and, by continuity, at $\BFlambda_0$.

For $\ell=1$, the hyperplanes of $\mathcal H^*(D)$ are points; we sort them
in $O(\tau\log\tau)$ time, store an optimal vertex for each of the at most
$\tau+1$ open intervals, and answer a query by binary search in
$O(\log\tau)$ time.
\end{proof}

\subsection{Lattice polytopes}
\label{subsec:lattice-ray-shooting}

Let $\mathcal P\subseteq[0,K]^n$ be a lattice polytope and let
$\BFc_0,\ldots,\BFc_\ell\in\mathbb Z^n$ with $\BFc_1,\ldots,\BFc_\ell$
linearly independent, as in Theorem~\ref{thm:lattice-successive-minima}, and
let $M:=\prod_{i=1}^{\ell}(K\lambda_i(\mathcal L)+1)$.

\begin{proposition}\label{pro:query-lattice}After solving at most $M$ linear optimization problems over
$\mathcal P$ with $\ell$ additional equality constraints, and a preprocessing
that takes $O(M^{\lfloor(\ell+1)/2\rfloor}\log^{O(1)}M)$ time and
$O(M^{\lfloor(\ell+1)/2\rfloor}\log^{O(1)}M+nM)$ space, an optimal solution, not necessarily a vertex of $\mathcal P$, can be
returned for every $\BFlambda\in\BFLambda$ in $O(\log M)$ time. For $\ell=1$, the preprocessing
takes $O(M\log M)$ time and $O(nM)$ space.
\end{proposition}

\begin{proof}
Let $\hat{\BFc}_1,\ldots,\hat{\BFc}_\ell$ be the greedy vectors,
computed as in Proposition~\ref{pro:compute-successive-minima}. As in the
proof of Theorem~\ref{thm:lattice-successive-minima}, they span
$\operatorname{span}\{\BFc_1,\ldots,\BFc_\ell\}$, so the proof of
Theorem~\ref{thm:lattice-polytope-norm-bound} applies with
$\hat{\BFc}_0:=\BFc_0$ and $k=\ell$. It gives an affine map $\BFmu$ such that
\begin{equation}\label{eq:query-objective}
\BFc(\BFlambda)^\top\BFx=\BFc_0^\top\BFx+\sum_{i=1}^{\ell}\mu_i(\BFlambda)\,\hat{\BFc}_i^\top\BFx
\qquad\text{for all }\BFx\in\mathbb R^n,\ \BFlambda\in\operatorname{aff}\BFLambda,
\end{equation}
and, for every vertex $\BFv$ of $\mathcal P$, $\hat{\BFc}_i^\top\BFv$ is an
integer in an interval $I_i$ that contains
$K\|\hat{\BFc}_i\|_1+1=K\lambda_i(\mathcal L)+1$ integers, by
Lemma~\ref{lem:greedy-successive-minima}. Let $\mathcal M$ be the set of
integer vectors $\BFm$ with $m_i\in I_i$ for $i=1,\ldots,\ell$, so that
$|\mathcal M|=M$. For each $\BFm\in\mathcal M$, we solve
$\max\{\BFc_0^\top\BFx:\ \BFx\in\mathcal P,\ \hat{\BFc}_i^\top\BFx=m_i,\ i=1,\ldots,\ell\}$
and, if it is feasible, we let $\BFx^{\BFm}$ be an optimal solution and
$L_{\BFm}(\BFlambda):=\BFc(\BFlambda)^\top\BFx^{\BFm}$; the
solutions $\BFx^{\BFm}$ take $O(nM)$ space. We claim that
\[
\max_{\BFx\in\mathcal P}\BFc(\BFlambda)^\top\BFx
=\max_{\BFm}L_{\BFm}(\BFlambda)
\qquad\text{for every }\BFlambda\in\BFLambda,
\]
where the second maximum is over the feasible $\BFm\in\mathcal M$. The
inequality $\ge$ holds because each $\BFx^{\BFm}$ lies in $\mathcal P$.
Conversely, let $\BFv$ be an optimal vertex for $\BFlambda$ and let
$\BFm:=(\hat{\BFc}_1^\top\BFv,\ldots,\hat{\BFc}_\ell^\top\BFv)\in\mathcal M$. Then $\BFx^{\BFm}$ exists and
$\BFc_0^\top\BFx^{\BFm}\ge\BFc_0^\top\BFv$, so
$L_{\BFm}(\BFlambda)\ge\BFc(\BFlambda)^\top\BFv$
by~\eqref{eq:query-objective}. This proves the claim; in particular,
$\BFx^{\BFm}$ is optimal for $\BFlambda$ whenever $L_{\BFm}(\BFlambda)$ is
maximum.

Thus a query amounts to finding a maximum among at most $M$ affine
functions at $\BFlambda$. Write $L_{\BFm}(\BFlambda)=\beta_{\BFm}+\BFgamma_{\BFm}^\top\BFlambda$,
and let $\mathcal U:=\{(\BFlambda,z)\in\mathbb R^{\ell+1}:\ z\ge L_{\BFm}(\BFlambda)\text{ for all }\BFm\}$.
The point $(\BFlambda,z_0)$ with
$z_0:=\max_{\BFm}\beta_{\BFm}+\|\BFlambda\|_\infty\max_{\BFm}\|\BFgamma_{\BFm}\|_1$
lies in $\mathcal U$, and $z_0$ is computed in constant time once the two
maxima are stored. The vertical ray from $(\BFlambda,z_0)$ downward leaves
$\mathcal U$ through a hyperplane $\{z=L_{\BFm}(\BFlambda)\}$ with
$L_{\BFm}(\BFlambda)$ maximum. The ray-shooting structure of Matou{\v s}ek and
Schwarzkopf~\cite{MatousekSchwarzkopf1993RayShooting}
answers such queries in $O(\log M)$ time after a
preprocessing with the stated time and space. For $\ell=1$, we compute the upper envelope of the at most
$M$ lines in $O(M\log M)$ time and store its breakpoints in sorted order; a
query is then answered by binary search in $O(\log M)$ time.
\end{proof}

Both structures are useful when many queries are answered for the same
polytope and objective vectors: a query does not access $\mathcal P$, so, for
instance, no independence oracle is called in
Proposition~\ref{pro:query-edge-directions} when $\mathcal P$ is a matroid
base polytope. The price is the preprocessing, whose size is governed by the
bounds of Theorems~\ref{t:few-edge-directions} and~\ref{t:lattice-bound}.

\section{Conclusions}
We gave upper bounds on the number of critical regions of parametric linear
programs with several parameters and a convex parameter domain. The bound of
Theorem~\ref{t:few-edge-directions} depends on the number of relevant
hyperplanes defined by the edge directions of $\mathcal P$ and is attained by
zonotopes; it gives polynomial bounds for matroid base polytopes,
polymatroids, and greedy-like polytopes for every fixed number of parameters.
The bound of Theorem~\ref{t:lattice-bound} applies to lattice polytopes with
integer objectives and extends Carstensen's bound for $0/1$ problems to any
number of parameters. Both structures also yield data structures that return
an optimal solution for a given parameter value in time logarithmic in the
corresponding bound.

These structures do not explain all cases in which the number of critical
regions is small. For the shortest-path problem with one parameter on a graph
$G=(V,E)$ without cycles of negative cost, there are at most
$|V|^{\log|V|+O(1)}$ critical regions~\cite{gusfield1980}. However,
the path polytope can have
$2^{\Omega(|V|)}$ edge directions, and thus the bound of
Theorem~\ref{t:few-edge-directions} can be exponential in $|V|$. On the other hand, the bound of
Theorem~\ref{t:lattice-bound} requires integer objectives and grows with
their entries.

Gusfield's bound can be derived by applying a series of polyhedral operations: for layered graphs,
the path polytope is the convex hull of a union of Minkowski sums of smaller
path polytopes, and for $\ell=1$ the number of critical regions is at most
additive under both operations~\cite{gusfield1980,HrubesYehudayoff2021}. This
fails for $\ell>1$, since a zonotope generated by $t$ segments can have
$\sum_{i=0}^{\ell}\binom{t}{i}$ critical regions. Chillara, Gajjar, and
Raja~\cite{ChillaraGajjarRaja2026ShortestPathsLinear} bounded the number of
critical regions for shortest paths with several parameters by a different combinatorial argument. It remains open how Minkowski sums, convex hulls of
unions, and extended formulations affect the number of critical regions when
$\ell>1$ and $\BFLambda$ is a general convex set.

\subsection*{Use of generative artificial intelligence}
The main results of Sections~\ref{sec:Polytope with few edge directions}
and~\ref{sec:lattice-polytope} were obtained without the use of AI.
We used Claude models (Anthropic) to broaden the literature review, to help
develop the query algorithms of Section~\ref{sec:offline-online},
and to improve the presentation. The authors checked all cited
results against the original sources, verified all statements and proofs,
and take full responsibility for the manuscript.

\bibliographystyle{amsplain}
\bibliography{reference}

\providecommand{\bysame}{\leavevmode\hbox to3em{\hrulefill}\thinspace}
\providecommand{\MR}{\relax\ifhmode\unskip\space\fi MR }
% \MRhref is called by the amsart/book/proc definition of \MR.
\providecommand{\MRhref}[2]{%
  \href{http://www.ams.org/mathscinet-getitem?mr=#1}{#2}
}
\providecommand{\href}[2]{#2}
\begin{thebibliography}{10}

\bibitem{AdlerMonteiro1992GeometricViewParametricLP}
I.~Adler and R.~D.~C. Monteiro, \emph{A geometric view of parametric linear programming}, Algorithmica \textbf{8} (1992), 161--176.

\bibitem{Andrews1963}
G.~E. Andrews, \emph{A lower bound for the volume of strictly convex bodies with many boundary lattice points}, Transactions of the American Mathematical Society \textbf{106} (1963), no.~2, 270--279.

\bibitem{AraiUenoKajitani1993GeneralizationParametricMaxFlow}
T.~Arai, S.~Ueno, and Y.~Kajitani, \emph{Generalization of a theorem on the parametric maximum flow problem}, Discrete Applied Mathematics \textbf{41} (1993), no.~1, 69--74.

\bibitem{BaoticBorrelliBemporadMorari2008}
M.~Baoti{\'c}, F.~Borrelli, A.~Bemporad, and M.~Morari, \emph{Efficient on-line computation of constrained optimal control}, SIAM Journal on Control and Optimization \textbf{47} (2008), no.~5, 2470--2489.

\bibitem{Barany2008RandomPoints}
I.~B{\'a}r{\'a}ny, \emph{Random points and lattice points in convex bodies}, Bulletin of the American Mathematical Society \textbf{45} (2008), no.~3, 339--365.

\bibitem{BaranyLarman1998}
I.~B{\'a}r{\'a}ny and D.~G. Larman, \emph{The convex hull of the integer points in a large ball}, Mathematische Annalen \textbf{312} (1998), 167--181.

\bibitem{BorelliBemporadMorari2003MPLP}
F.~Borrelli, A.~Bemporad, and M.~Morari, \emph{Geometric algorithm for multiparametric linear programming}, Journal of Optimization Theory and Applications \textbf{118} (2003), no.~3, 515--540.

\bibitem{Buck1943PartitionSpace}
R.~C. Buck, \emph{Partition of space}, The American Mathematical Monthly \textbf{50} (1943), no.~9, 541--544.

\bibitem{Carstensen1983MP}
P.~J. Carstensen, \emph{Complexity of some parametric integer and network programming problems}, Mathematical Programming \textbf{26} (1983), no.~1, 64--75.

\bibitem{Carstensen1983}
\bysame, \emph{The complexity of some problems in parametric linear and combinatorial programming}, Ph.D. thesis, The University of Michigan, 1983.

\bibitem{chazelle1993cutting}
B.~Chazelle, \emph{Cutting hyperplanes for divide-and-conquer}, Discrete \& Computational Geometry \textbf{9} (1993), no.~1, 145--158.

\bibitem{chazelle1996linear}
B.~Chazelle and J.~Matou{\v{s}}ek, \emph{On linear-time deterministic algorithms for optimization problems in fixed dimension}, Journal of Algorithms \textbf{21} (1996), no.~3, 579--597.

\bibitem{ChillaraGajjarRaja2026ShortestPathsLinear}
S.~Chillara, K.~Gajjar, and N.~Raja, \emph{Shortest paths with linear edge weights}, Technical Report TR26-142, Electronic Colloquium on Computational Complexity, 2026.

\bibitem{Correa2017}
J.~R. Correa, T.~Harks, V.~J.~C. Kreuzen, and J.~Matuschke, \emph{Fare evasion in transit networks}, Operations Research \textbf{65} (2017), no.~1, 165--183.

\bibitem{CorreiaPaqueteFigueira2021}
P.~Correia, L.~Paquete, and J.~R. Figueira, \emph{Finding multi-objective supported efficient spanning trees}, Computational Optimization and Applications \textbf{78} (2021), no.~2, 491--528.

\bibitem{DadushHaehnle2016ShadowSimplex}
D.~Dadush and N.~H{\"a}hnle, \emph{On the shadow simplex method for curved polyhedra}, Discrete \& Computational Geometry \textbf{56} (2016), 882--909.

\bibitem{Dey1998PlanarKSets}
T.~K. Dey, \emph{Improved bounds for planar {\it k}-sets and related problems}, Discrete \& Computational Geometry \textbf{19} (1998), no.~3, 373--382.

\bibitem{Ehrgott2005Multicriteria}
M.~Ehrgott, \emph{Multicriteria optimization}, 2nd ed., Springer, Berlin, Heidelberg, 2005.

\bibitem{EisnerSeverance1976RecordSegmentation}
M.~J. Eisner and D.~G. Severance, \emph{Mathematical techniques for efficient record segmentation in large shared databases}, Journal of the ACM \textbf{23} (1976), no.~4, 619--635.

\bibitem{Eppstein1998GeometricLowerBoundsParametricMatroid}
D.~Eppstein, \emph{Geometric lower bounds for parametric matroid optimization}, Discrete \& Computational Geometry \textbf{20} (1998), no.~4, 463--476.

\bibitem{Eppstein2023StrongerLowerBoundParametricMST}
\bysame, \emph{A stronger lower bound on parametric minimum spanning trees}, Algorithmica \textbf{85} (2023), no.~6, 1738--1753.

\bibitem{FernandezBaca1990SpaceSweepParametricOptimization}
D.~Fern{\'a}ndez-Baca, \emph{Space-sweep algorithms for parametric optimization}, Proceedings of the 2nd Scandinavian Workshop on Algorithm Theory (SWAT), Lecture Notes in Computer Science, vol. 447, Springer, 1990, pp.~264--275.

\bibitem{FernandezBacaSrinivasan1991MinimizationDiagramTwoParameter}
D.~Fern{\'a}ndez-Baca and S.~Srinivasan, \emph{Constructing the minimization diagram of a two-parameter problem}, Operations Research Letters \textbf{10} (1991), no.~2, 87--93.

\bibitem{GajjarRadhakrishnan2019ParametricShortestPathsPlanar}
K.~Gajjar and J.~Radhakrishnan, \emph{Parametric shortest paths in planar graphs}, Proceedings of the 60th Annual Symposium on Foundations of Computer Science (FOCS), IEEE, 2019, pp.~876--895.

\bibitem{Gal1995PostoptimalAnalyses2ed}
T.~Gal, \emph{Postoptimal analyses, parametric programming, and related topics: Degeneracy, multicriteria decision making, redundancy}, 2nd ed., Walter de Gruyter, Berlin, 1995.

\bibitem{GalNedoma1972MLP}
T.~Gal and J.~Nedoma, \emph{Multiparametric linear programming}, Management Science \textbf{18} (1972), no.~7, 406--422.

\bibitem{GassSaaty1955Parametric}
S.~I. Gass and T.~L. Saaty, \emph{The computational algorithm for the parametric objective function}, Naval Research Logistics Quarterly \textbf{2} (1955), 39--45.

\bibitem{GritzmannSturmfels1993}
P.~Gritzmann and B.~Sturmfels, \emph{Minkowski addition of polytopes: Computational complexity and applications to {G}r{\"o}bner bases}, SIAM Journal on Discrete Mathematics \textbf{6} (1993), no.~2, 246--269.

\bibitem{gusfield1980}
D.~Gusfield, \emph{Sensitivity analysis for combinatorial optimization}, Ph.D. thesis, University of California, Berkeley, 1980.

\bibitem{HausbrandtRuzika2025}
N.~Hausbrandt and S.~Ruzika, \emph{Multi-parametric matroids: Applications to interdiction and weight set decomposition}, arXiv:2503.08178, 2025.

\bibitem{HrubesYehudayoff2021}
P.~Hrube{\v s} and A.~Yehudayoff, \emph{Shadows of {Newton} polytopes}, 36th Computational Complexity Conference (CCC 2021), Leibniz International Proceedings in Informatics (LIPIcs), vol. 200, Schloss Dagstuhl -- Leibniz-Zentrum f{\"u}r Informatik, 2021, pp.~9:1--9:23.

\bibitem{JonesGriederRakovic2006}
C.~N. Jones, P.~Grieder, and S.~V. Rakovi{\'c}, \emph{A logarithmic-time solution to the point location problem for parametric linear programming}, Automatica \textbf{42} (2006), no.~12, 2215--2218.

\bibitem{Lenstra1983FixedVariables}
H.~W. Lenstra, Jr., \emph{Integer programming with a fixed number of variables}, Mathematics of Operations Research \textbf{8} (1983), no.~4, 538--548.

\bibitem{matousek2002lectures}
J.~Matou{\v{s}}ek, \emph{Lectures on discrete geometry}, Graduate Texts in Mathematics, vol. 212, Springer, New York, 2002.

\bibitem{MatousekSchwarzkopf1993RayShooting}
J.~Matou{\v{s}}ek and O.~Schwarzkopf, \emph{On ray shooting in convex polytopes}, Discrete \& Computational Geometry \textbf{10} (1993), 215--232.

\bibitem{Mulmuley1999LowerBoundsParallel}
K.~Mulmuley, \emph{Lower bounds in a parallel model without bit operations}, SIAM Journal on Computing \textbf{28} (1999), no.~4, 1460--1509.

\bibitem{MulmuleyShah2001LowerBoundShortestPath}
K.~Mulmuley and P.~Shah, \emph{A lower bound for the shortest path problem}, Journal of Computer and System Sciences \textbf{63} (2001), no.~2, 253--267.

\bibitem{Murty1980ComputationalComplexityParametricLP}
K.~G. Murty, \emph{Computational complexity of parametric linear programming}, Mathematical Programming \textbf{19} (1980), 213--219.

\bibitem{NemeschRuzikaThielenWittmann2025SurveyLP}
L.~Nemesch, S.~Ruzika, C.~Thielen, and A.~Wittmann, \emph{A survey of exact and approximation algorithms for linear-parametric optimization problems}, Journal of Global Optimization \textbf{93} (2025), 299--333.

\bibitem{Onn2003ConvexMatroid}
S.~Onn, \emph{Convex matroid optimization}, SIAM Journal on Discrete Mathematics \textbf{17} (2003), 249--253.

\bibitem{OnnRothblum2004ConvexCombinatorialOptimization}
S.~Onn and U.~G. Rothblum, \emph{Convex combinatorial optimization}, Discrete \& Computational Geometry \textbf{32} (2004), no.~4, 549--566.

\bibitem{OnnRothblumTangir2005}
S.~Onn, U.~G. Rothblum, and Y.~Tangir, \emph{Edge-directions of standard polyhedra with applications to network flows}, Journal of Global Optimization \textbf{33} (2005), no.~1, 109--122.

\bibitem{OnnSchulman2001VectorPartition}
S.~Onn and L.~J. Schulman, \emph{The vector partition problem for convex objective functions}, Mathematics of Operations Research \textbf{26} (2001), no.~3, 583--590.

\bibitem{SchulzeKlamrothStiglmayr2019ExtremeSupported}
B.~Schulze, K.~Klamroth, and M.~Stiglmayr, \emph{Multi-objective unconstrained combinatorial optimization: a polynomial bound on the number of extreme supported solutions}, Journal of Global Optimization \textbf{74} (2019), 495--522.

\bibitem{ScottGeunes2025NormalFanProjection}
J.~R. Scott and J.~Geunes, \emph{A normal fan projection algorithm for low-rank optimization}, Mathematical Programming \textbf{209} (2025), 681--702.

\bibitem{Scutella2007NoteParametricMaximumFlowReoptimization}
M.~G. Scutell{\`a}, \emph{A note on the parametric maximum flow problem and some related reoptimization issues}, Annals of Operations Research \textbf{150} (2007), 231--244.

\bibitem{Seipp2013AdjacencyCardinality}
F.~Seipp, \emph{On adjacency, cardinality, and partial dominance in discrete multiple objective optimization}, Ph.D. thesis, Technische Universit{\"a}t Kaiserslautern, Kaiserslautern, Germany, 2013.

\bibitem{SharirSmorodinskyTardos2001kSets}
M.~Sharir, S.~Smorodinsky, and G.~Tardos, \emph{An improved bound for {$k$}-sets in three dimensions}, Discrete \& Computational Geometry \textbf{26} (2001), no.~2, 195--204.

\bibitem{Storjohann2013}
A.~Storjohann, \emph{Algorithms for matrix canonical forms}, Ph.D. thesis, Swiss Federal Institute of Technology Zurich (ETH Zürich), Zurich, Switzerland, 2000, Diss.\ ETH No.\ 13922.

\bibitem{Tokuyama2000CombinatoricsArrangementsParametricMatroids}
T.~Tokuyama, \emph{Combinatorics on arrangements and parametric matroids: A bridge between computational geometry and combinatorial optimization}, IEICE Transactions on Information and Systems \textbf{E83-D} (2000), no.~3, 362--371.

\bibitem{TondelJohansenBemporad2003BinarySearchTree}
P.~T{\o}ndel, T.~A. Johansen, and A.~Bemporad, \emph{Evaluation of piecewise affine control via binary search tree}, Automatica \textbf{39} (2003), no.~5, 945--950.

\bibitem{Topkis1984AdjacencyPolymatroids}
D.~M. Topkis, \emph{Adjacency on polymatroids}, Mathematical Programming \textbf{30} (1984), no.~2, 229--237.

\bibitem{ziegler1995lectures}
G.~M. Ziegler, \emph{Lectures on polytopes}, Graduate Texts in Mathematics, vol. 152, Springer, New York, NY, 1995.

\bibitem{ZivaljevicVrecica1992ColoredTverberg}
R.~T. {\v{Z}}ivaljevi{\'c} and S.~T. Vre{\'c}ica, \emph{The colored {Tverberg's} problem and complexes of injective functions}, Journal of Combinatorial Theory, Series A \textbf{61} (1992), no.~2, 309--318.

\end{thebibliography}

\appendix
\section{\texorpdfstring{Proofs for Sections~\ref{sec:basic-results} and~\ref{sec:Polytope with few edge directions}}{Proofs for Sections 3 and 4}}

\begin{proof}[Proof of Proposition~\ref{pro:constant-optimal-face-on-ri}]
Since $\BFlambda_0\in R(F)$, it is clear
that $F\subseteq F_0$. Hence, $R(F_0)\subseteq R(F)$. To show
$R(F)\subseteq R(F_0)$, fix a point $\BFx\in F$. For any $\BFz\in F_0$,
we have $\BFc(\BFlambda)^\top(\BFx-\BFz)\ge 0$ for all
$\BFlambda\in R(F)$. On the other hand, because $\BFz\in F_0$, we have
$\BFc(\BFlambda_0)^\top(\BFx-\BFz)=0$.

Since $\BFlambda_0\in\operatorname{ri}R(F)$, for any
$\BFlambda\in R(F)$, there exists $\epsilon>0$ such that $(1+\epsilon)\BFlambda_0-\epsilon\BFlambda\in R(F)$. Hence,
\[
0\le
\BFc((1+\epsilon)\BFlambda_0-\epsilon\BFlambda)^\top(\BFx-\BFz)
=
-\epsilon\BFc(\BFlambda)^\top(\BFx-\BFz).
\]
Thus $\BFc(\BFlambda)^\top(\BFx-\BFz)\le 0$. Therefore,
$\BFc(\BFlambda)^\top(\BFx-\BFz)=0$ for all $\BFlambda\in R(F)$.

Therefore, for every $\BFlambda\in R(F)$ and every $\BFz\in F_0$, we have
$\BFc(\BFlambda)^\top\BFz=\BFc(\BFlambda)^\top\BFx$. Since
$\BFx\in F$ is optimal for every $\BFlambda\in R(F)$, every point
$\BFz\in F_0$ is also optimal for every $\BFlambda\in R(F)$. Thus
$R(F)\subseteq R(F_0)$, and hence $R(F)=R(F_0)$.
\end{proof}

\begin{proof}[Proof of Proposition~\ref{pro:face-tie-equality}]
Fix $\BFx_1,\BFx_2\in F$ and consider the affine function
$g(\BFlambda):=\BFc(\BFlambda)^\top(\BFx_1-\BFx_2)$. By the definition of
$R(F)$, both $\BFx_1$ and $\BFx_2$ are optimal for every
$\BFlambda\in R(F)$, so $g$ vanishes on $R(F)$, and hence on
$\operatorname{aff}R(F)$. Since $R(F)\subseteq\BFLambda$ and, $R(F)$ being a critical region,
$\dim R(F)=\dim\BFLambda$, we have $\operatorname{aff}R(F)=\operatorname{aff}\BFLambda$.
Therefore $g$ vanishes on $\BFLambda$.
\end{proof}

\begin{proof}[Proof of Lemma~\ref{lem:subdivision}]
We first show that the critical regions cover $\BFLambda$. For each vertex $\BFv$ of $\mathcal P$, the set $R(\{\BFv\})$ is the
intersection of $\BFLambda$ with finitely many closed halfspaces. It is
therefore convex and closed relative to $\BFLambda$. Since a linear function
attains its maximum over $\mathcal P$ at a vertex,
$\BFLambda=\bigcup_{\BFv}R(\{\BFv\})$.

Let $U$ be the union of those sets $R(\{\BFv\})$ with
$\dim R(\{\BFv\})=\dim\BFLambda$. Then $U$ is closed relative to
$\BFLambda$, as a finite union of relatively closed sets. Its complement
$\BFLambda\setminus U$ is contained in a finite union of convex sets of
dimension less than $\dim\BFLambda$. That union has empty interior relative
to $\operatorname{aff}\BFLambda$.

Now let $\BFlambda\in\BFLambda$ and let $N$ be any neighborhood of
$\BFlambda$. Since $\BFLambda$ is convex, we have
$\BFLambda\subseteq\operatorname{cl}(\operatorname{ri}\BFLambda)$, so
$N\cap\operatorname{ri}\BFLambda$ is a nonempty set that is open
relative to $\operatorname{aff}\BFLambda$.
This set therefore meets $U$.
Hence every neighborhood of $\BFlambda$ meets $U$, that is,
$\BFlambda\in\operatorname{cl}U$, the closure of $U$ relative to $\BFLambda$.
As $\BFlambda$ was arbitrary, $U\subseteq\BFLambda\subseteq\operatorname{cl}U$.
Since $U$ is closed relative to $\BFLambda$, we have $\operatorname{cl}U=U$,
and hence $U=\BFLambda$.

Finally, let $R(\{\BFv\})$ be full-dimensional, and choose
$\BFlambda_0\in\operatorname{ri}R(\{\BFv\})$. Put
$F_0:=\argmax_{\BFx\in\mathcal P}\BFc(\BFlambda_0)^\top\BFx$. By
Proposition~\ref{pro:constant-optimal-face-on-ri}, $R(\{\BFv\})=R(F_0)$. Thus
$R(F_0)$ is full-dimensional, and $F_0$ is the maximal optimal face at a point
of its relative interior. In other words, $R(\{\BFv\})$ is a critical region.

Now let $R(F)$ and $R(F')$ be critical regions with
$\dim\bigl(R(F)\cap R(F')\bigr)=\dim\BFLambda$. By
Definition~\ref{def:critical-region} and the observation following it, $F$
is the maximal optimal face at every point of $\operatorname{ri}R(F)$, and
$F'$ is the maximal optimal face at every point of
$\operatorname{ri}R(F')$. The three
convex sets $R(F)\cap R(F')$, $R(F)$ and $R(F')$ then have the same affine
hull $\operatorname{aff}\BFLambda$. For convex sets $A\subseteq B$ with the
same affine hull, $\operatorname{ri}A\subseteq\operatorname{ri}B$. Hence
there is a point $\BFlambda\in\operatorname{ri}R(F)\cap\operatorname{ri}R(F')$.
Therefore the
maximal optimal face at $\BFlambda$ equals both $F$ and $F'$, so
$F=F'$, and the two regions coincide. Moreover, if $\operatorname{ri}R(F)$ and
$\operatorname{ri}R(F')$ share a point, then, since both sets are open
relative to $\operatorname{aff}\BFLambda$, their intersection has dimension
$\dim\BFLambda$, and the regions coincide by what we have just shown.
\end{proof}

\begin{proof}[Proof of Lemma~\ref{lem:parameter-space-reductions}]
Let $\mathcal C:=\BFc(\BFLambda)\subseteq\mathbb R^n$ and
$\ell^*:=\dim\mathcal C$. Choose a point $\BFb_0\in\mathcal C$, and let
$W:=\operatorname{aff}(\mathcal C)-\BFb_0$ be the linear subspace parallel
to $\operatorname{aff}(\mathcal C)$. Choose a basis
$\BFb_1,\ldots,\BFb_{\ell^*}$ of $W$, and define the affine isomorphism
\[
T:\mathbb R^{\ell^*}\to\operatorname{aff}(\mathcal C),
\qquad
T(\BFmu)
:=
\BFb_0+\sum_{i=1}^{\ell^*}\mu_i\BFb_i.
\]
This is the map $\widetilde{\BFc}$ in the statement of the lemma, with $\widetilde{\BFc}_i=\BFb_i$ for $i=0,\ldots,\ell^*$.

Set $\widetilde{\BFLambda}:=T^{-1}(\mathcal C)$. Since $\mathcal C$ is
convex and has dimension $\ell^*$, the set $\widetilde{\BFLambda}$ is a
full-dimensional convex set in $\mathbb R^{\ell^*}$. The reduced problem is
\[
\widetilde{\phi}(\BFmu)
:=
\max\left\{
T(\BFmu)^\top\BFx:
\BFx\in\mathcal P
\right\},
\qquad
\BFmu\in\widetilde{\BFLambda}.
\]

Since affine maps commute with affine hulls,
$\BFc(\operatorname{aff}\BFLambda)
=\operatorname{aff}(\mathcal C)$. Hence, the map
\[
\rho
:=
T^{-1}\circ\BFc
:
\operatorname{aff}\BFLambda
\to
\mathbb R^{\ell^*}
\]
is a well-defined affine surjection satisfying
\[
\rho(\BFLambda)=\widetilde{\BFLambda},
\qquad
\BFc(\BFlambda)=T(\rho(\BFlambda))
\quad
\text{for every }\BFlambda\in\BFLambda.
\]

For each nonempty face $F$ of $\mathcal P$, let $R(F)$ denote its region
in the original parameter domain, and let $\widetilde R(F)$ denote the
corresponding region in the reduced parameter domain. Since the original
and reduced problems have the same objective vector whenever
$\BFmu=\rho(\BFlambda)$, we have
\[
R(F)
=
\BFLambda\cap\rho^{-1}\bigl(\widetilde R(F)\bigr),
\qquad
\rho\bigl(R(F)\bigr)
=
\widetilde R(F).
\]

We next show that the dimension condition is preserved. Suppose first that
$\dim R(F)=\dim\BFLambda$. Then
$\operatorname{aff}R(F)=\operatorname{aff}\BFLambda$, and therefore
\[
\operatorname{aff}\widetilde R(F)
=
\rho\bigl(\operatorname{aff}R(F)\bigr)
=
\rho\bigl(\operatorname{aff}\BFLambda\bigr)
=
\mathbb R^{\ell^*}.
\]
Hence, $\dim\widetilde R(F)=\ell^*$.

Conversely, suppose that $\dim\widetilde R(F)=\ell^*$, and choose
$\BFmu_0\in\operatorname{int}\widetilde R(F)$. Since
$\widetilde R(F)\subseteq\widetilde{\BFLambda}$, we have
$\BFmu_0\in\operatorname{int}\widetilde{\BFLambda}$. Moreover, affine
maps send relative interiors of convex sets onto the relative interiors of
their images, so
$\rho(\operatorname{ri}\BFLambda)
=\operatorname{int}\widetilde{\BFLambda}$.
Hence, there exists $\BFlambda_0\in\operatorname{ri}\BFLambda$ such that
$\rho(\BFlambda_0)=\BFmu_0$.

The set
$U:=\operatorname{ri}\BFLambda
\cap\rho^{-1}\bigl(\operatorname{int}\widetilde R(F)\bigr)$
is a nonempty relatively open subset of
$\operatorname{aff}\BFLambda$ contained in $R(F)$. Consequently,
$\operatorname{aff}U=\operatorname{aff}\BFLambda$, and hence
$\dim R(F)=\dim\BFLambda$. We conclude that
\[
\dim R(F)=\dim\BFLambda
\quad\Longleftrightarrow\quad
\dim\widetilde R(F)=\ell^*.
\]

The associated maximal optimal face is also preserved. Since
$\rho\bigl(\operatorname{ri}R(F)\bigr)
=\operatorname{ri}\widetilde R(F)$ and
$\BFc(\BFlambda)=T(\rho(\BFlambda))$, we have
\[
F
=
\operatorname*{arg\,max}_{\BFx\in\mathcal P}
\BFc(\BFlambda_0)^\top\BFx
\]
for some $\BFlambda_0\in\operatorname{ri}R(F)$ if and only if
\[
F
=
\operatorname*{arg\,max}_{\BFx\in\mathcal P}
T(\BFmu_0)^\top\BFx
\]
for some $\BFmu_0\in\operatorname{ri}\widetilde R(F)$. Thus, the
reduction induces a bijection between critical regions and preserves their
associated maximal optimal faces.

Finally, fix $\BFz\in\mathbb R^n$, let $H_{\BFz}$ be as
in~\eqref{eq:hyperplane}, and define
\[
\widetilde H_{\BFz}
:=
\{\BFmu\in\mathbb R^{\ell^*}:
T(\BFmu)^\top\BFz=0\}.
\]
Since $\BFc(\BFlambda)=T(\rho(\BFlambda))$, we have
$H_{\BFz}\cap\operatorname{aff}\BFLambda
=\rho^{-1}(\widetilde H_{\BFz})$. Moreover,
$\rho(\operatorname{ri}\BFLambda)
=\operatorname{int}\widetilde{\BFLambda}$ and
$\rho(\BFLambda)=\widetilde{\BFLambda}$. Therefore,
\[
H_{\BFz}\cap\operatorname{ri}\BFLambda\neq\emptyset,\
\BFLambda\nsubseteq H_{\BFz}
\iff
\widetilde H_{\BFz}\cap
\operatorname{int}\widetilde{\BFLambda}\neq\emptyset,\
\widetilde{\BFLambda}\nsubseteq\widetilde H_{\BFz}.
\]
Thus, the reduction also preserves the relevant hyperplanes.
\end{proof}

\begin{proof}[Proof of Lemma~\ref{lem:critical-normal-cells}]
Recall that, after the reduction of Lemma~\ref{lem:parameter-space-reductions}, $\BFLambda$ is full-dimensional and the affine map $\BFc(\cdot)$ is injective.
Hence
$\dim \BFc(\BFLambda)=\ell$ and
$\BFc(\operatorname{int}\BFLambda)=\operatorname{ri}\BFc(\BFLambda)$.

Suppose first that $R(F)$ is a critical region.
We now show that
\[
\BFc\bigl(\operatorname{int}R(F)\bigr)
=
\operatorname{ri}\BFc(\BFLambda)\cap N_Q(F).
\]
We first prove the inclusion ``$\subseteq$''. We have
$\BFc(\operatorname{int}R(F))\subseteq N_Q(F)$, since
$F=\argmax_{\BFx\in Q}\BFc(\BFlambda)^\top\BFx$ for every
$\BFlambda\in\operatorname{int}R(F)$ by the observation following
Definition~\ref{def:critical-region}. Moreover,
$\operatorname{int}R(F)\subseteq\operatorname{int}\BFLambda$, and hence
$\BFc(\operatorname{int}R(F))\subseteq\BFc(\operatorname{int}\BFLambda)
=\operatorname{ri}\BFc(\BFLambda)$.

Conversely, let $\BFc^*\in\operatorname{ri}\BFc(\BFLambda)\cap N_Q(F)$.
Since $\operatorname{ri}\BFc(\BFLambda)=\BFc(\operatorname{int}\BFLambda)$, we
have $\BFc^*=\BFc(\BFlambda^*)$ for some $\BFlambda^*\in\operatorname{int}\BFLambda$,
and since $\BFc^*\in N_Q(F)$, the face $F$ is the set of optimal solutions
at $\BFlambda^*$. It suffices to show that
$\BFlambda^*\in\operatorname{int}R(F)$.
Let $V$ be the set of vertices of $Q$, and fix a vertex $\BFy_0$ of
$F$. No vertex $\BFw\in V\setminus F$ is optimal at $\BFlambda^*$, so
$\BFc(\BFlambda^*)^\top(\BFy_0-\BFw)>0$. These are finitely many strict
inequalities between affine functions of $\BFlambda$, and
$\BFlambda^*\in\operatorname{int}\BFLambda$. Hence there is a neighborhood
$N\subseteq\BFLambda$ of $\BFlambda^*$ such that
$\BFc(\BFlambda)^\top(\BFy_0-\BFw)>0$ for all $\BFlambda\in N$ and all
$\BFw\in V\setminus F$. Now fix $\BFlambda\in N$. Since $R(F)$ is a critical
region, Proposition~\ref{pro:face-tie-equality} shows that all points of $F$
have the objective value $\BFc(\BFlambda)^\top\BFy_0$. Together with the
inequalities above, the maximum of
$\BFc(\BFlambda)^\top\BFx$ over $V$, and therefore over $Q$, is
$\BFc(\BFlambda)^\top\BFy_0$. Hence every point of $F$ is optimal at $\BFlambda$,
that is, $\BFlambda\in R(F)$. Thus $N\subseteq R(F)$ and
$\BFlambda^*\in\operatorname{int}R(F)$, which proves the inclusion
``$\supseteq$''.

Since $\BFc(\cdot)$ is injective affine and $R(F)$ is full-dimensional,
we obtain
\[
\dim\BFc(\operatorname{int}R(F))
=
\dim\bigl(\operatorname{ri}\BFc(\BFLambda)\cap N_Q(F)\bigr)
=
\ell .
\]

Conversely, suppose that
\[
\BFc(\operatorname{int}R(F))
=
\operatorname{ri}\BFc(\BFLambda)\cap N_Q(F)
\quad\text{and}\quad
\dim\bigl(\operatorname{ri}\BFc(\BFLambda)\cap N_Q(F)\bigr)=\ell .
\]
Then
\[
\dim R(F)
=
\dim \BFc(R(F))
=
\dim \BFc(\operatorname{int}R(F))
=
\dim\bigl(\operatorname{ri}\BFc(\BFLambda)\cap N_Q(F)\bigr)
=
\ell .
\]
Hence $R(F)$ is a full-dimensional convex set, so its interior is
nonempty. Let $\BFlambda_0 \in \operatorname{int} R(F)$ be given, then we know $\BFc(\BFlambda_0) \in N_Q(F)$, therefore $F=\argmax_{\BFx\in Q}\BFc(\BFlambda_0)^\top\BFx$ and we conclude that $R(F)$ is a critical region.
\end{proof}

\begin{proof}[Proof of Lemma~\ref{lem:fan}]
Onn and Rothblum prove this
for the normal cones of vertices;
for all relatively open cones we
include the short argument. We show
that all $\BFc$ in a normal cone $N_{\mathcal Z}(G)$ of $\mathcal Z$ have the
same set of optimal solutions over $\mathcal P$. By
Lemma~\ref{lem:zonotope-fan}, the sign of $\BFc^\top\BFd_j$ is the same for
all $\BFc\in N_{\mathcal Z}(G)$, for every $j$. A vertex $\BFv$ of
$\mathcal P$ is optimal for $\BFc$ if and only if $\BFc^\top(\BFu-\BFv)\le0$
for every vertex $\BFu$ adjacent to $\BFv$, and each such $\BFu-\BFv$ is a
nonzero multiple of some $\BFd_j$. Hence the set of optimal vertices, and
therefore the set of optimal solutions, is the same for all
$\BFc\in N_{\mathcal Z}(G)$, that is, $N_{\mathcal Z}(G)$ is contained in a
normal cone of $\mathcal P$.
\end{proof}

\end{document}